\documentclass[11pt]{amsart}
\usepackage{amsmath,amssymb,amsthm,mathtools}
\usepackage[margin=1.1in]{geometry}
\usepackage{booktabs}
\usepackage[hidelinks]{hyperref}
\usepackage{enumitem}
\theoremstyle{definition}
\newtheorem*{exF}{Example F}
\newtheorem*{exD}{Example D}
\newtheorem*{conA}{Conjecture A}
\newtheorem*{conB}{Conjecture B}
\theoremstyle{plain}

\newtheorem{theorem}{Theorem}[section]
\newtheorem{lemma}[theorem]{Lemma}

\newtheorem*{EUconj}{Eisenbud--Ulrich Conjecture}
\newtheorem{proposition}[theorem]{Proposition}
\newtheorem{corollary}[theorem]{Corollary}
\newtheorem{conjecture}[theorem]{Conjecture}

\newtheorem*{thmA}{Theorem A}
\newtheorem{claim}{Claim}
\newtheorem*{thmB}{Theorem B}
\newtheorem*{thmC}{Theorem C}

\newtheorem*{thmE}{Theorem E}

\theoremstyle{definition}
\newtheorem{definition}[theorem]{Definition}
\newtheorem{example}[theorem]{Example}
\newtheorem{remark}[theorem]{Remark}

\newcommand{\NN}{\mathbb{N}}
\newcommand{\ZZ}{\mathbb{Z}}
\newcommand{\RR}{\mathcal{R}}
\newcommand{\FF}{\mathcal{F}}
\newcommand{\GG}{\mathcal{G}}
\newcommand{\rt}[1]{\widetilde{#1}}
\newcommand{\reg}{\operatorname{reg}}
\newcommand{\Th}{\Theta}

\title[The Eisenbud--Ulrich conjecture in two variables]{The Eisenbud--Ulrich conjecture for monomial ideals in two variables: counterexamples and a formula for the regularity}

\author{Biplab Dawn and Kumari Saloni}
\address{Department of Mathematics, Indian Institute of Technology Patna, Bihta, Patna 801106, India}
\email{biplabdawn43@gmail.com}
\address{Department of Mathematics, Indian Institute of Technology Patna, Bihta, Patna 801106, India}
\email{ksaloni@iitp.ac.in}

\subjclass[2020]{Primary 13A30, 13D45; Secondary 13P20, 20M14}
\keywords{Castelnuovo--Mumford regularity, Rees algebra, fiber cone, Ratliff--Rush closure, numerical semigroup, Frobenius number, projective monomial curve}

\begin{document}

\begin{abstract}
Eisenbud and Ulrich conjectured that the Rees algebra and the fiber cone of an $\mathfrak m$-primary ideal generated in single degree have the same Castelnuovo-Mumford regularity. For equigenerated $(x,y)$-primary monomial ideals $I\subset k[x,y]$, we prove the formula $\reg\RR(I)=\max\{\reg\FF(I),M(I)+1\}$, where $M(I)$ is a combinatorial invariant of two numerical semigroups attached to $I$, and we bound $M(I)$ by their Frobenius numbers. As applications, we construct counterexamples with $\reg\RR(I)-\reg\FF(I)=2$ and $3$, and an infinite family with difference $1$, and we answer two related questions of Rossi--Trung--Trung and Miranda-Neto--Queiroz in  the negative.
\end{abstract}

\maketitle

\section{Introduction}\label{intro}

Let $B=\bigoplus_{n\ge0}B_n$ be a standard graded algebra over a commutative Noetherian ring $B_0$, and let $B_+=\bigoplus_{n>0}B_n$ be the ideal of elements of positive degree. For a finitely generated graded $B$-module $M$ let $H^i_{B_+}(M)$ be the $i$-th local cohomology module of $M$ with respect to $B_+$, and put $a_i(M)=\max\{n:\ H^i_{B_+}(M)_n\neq0\}$, with $a_i(M)=-\infty$ if $H^i_{B_+}(M)=0$. The \emph{Castelnuovo--Mumford regularity} of $M$ is
\[
\reg M=\max\{a_i(M)+i:\ i\ge0\}.
\]
It is a fundamental invariant that controls the complexity of the graded structure of $M$, see \cite{EG}.

Now let $A$ be a standard graded algebra over a field $k$ with homogeneous maximal ideal $\mathfrak m$, and let $I\subset A$ be a homogeneous ideal. For the powers of $I$, Cutkosky, Herzog and Trung \cite{CHT}, Kodiyalam \cite{Ko} and Trung and Wang \cite{TW} showed that $\reg I^n$ is a linear function of $n$ for all $n\gg0$. The \emph{stability index}, i.e.\ the least $n$ from which $\reg I^n$ is linear, is however still poorly understood.
When $I$ is generated by forms of single degree, say $d$, Eisenbud and Ulrich \cite{EU} related the stability index to the structure of the Rees algebra $\RR(I)=\bigoplus_{n\ge0}I^n$  and the fiber cone  $\FF(I)=\bigoplus_{n\ge0}I^n/\mathfrak mI^n\cong k[I_d]$ of $I$. These are standard graded algebras, over $A$ and over $k$ respectively. In this context, they gave the following conjecture.
\begin{EUconj}[{\cite[Conjecture~1.3]{EU}}]
Let $A$ be a standard graded algebra over a field $k$, $\mathfrak m$ the maximal graded ideal of $A$ and $I\subseteq A$ an $\mathfrak m$-primary graded ideal generated by forms of single degree. Then
\begin{equation}\label{EU}
\reg\RR(I)=\reg\FF(I).
\end{equation}
\end{EUconj}
It is well known that $\reg \GG(I)=\reg\RR(I)\ge\reg\FF(I)$  where $\GG(I)$ denote  the associated graded ring $\GG(I)=\bigoplus_{n\ge0}I^n/I^{n+1}$ of $I$, see \cite{EU} and \cite{Tr98}.

Rossi, Trung and Trung \cite{RTT} showed that the equality in \eqref{EU} forces $A$ to be Buchsbaum. In fact Ulrich later resolved that the conjecture is meant for polynomial rings. In \cite{RTT}, authors proved that equality in \eqref{EU} holds when $\dim A=2$ and $\operatorname{depth}\GG(I)\ge\dim A-1$. A crucuial idea in their paper is the use of 
Ratliff-Rush filtration $\{\rt{I^n}\}$ \cite{RR,HLS,RS}. Cortadellas and Zarzuela \cite{CZ} studied the structure of the fiber cone of ideals of analytic spread one. Jayanthan and Nanduri \cite{JN} established upper bounds on $\reg \FF(I)$ and gave sufficient conditions for equality to hold. For monomial ideals in $k[x,y]$, Rossi, Trung and Trung proved that the equality in \eqref{EU} holds when $I$ has three generators and when $I$ contains $x^d$, $x^{d-1}y$ and $y^d$ \cite[Theorems~4.2 and 4.4]{RTT}. Using these characterizations and  Qui\~nonez's description of Ratliff--Rush closures of monomial ideals \cite{Q}, Trung \cite{Tr} designed algorithms for finding $\reg\RR(I)$ and $\reg\FF(I)$ and consequently finding a counterexample:
$
I=(x^{157},\,x^{98}y^{59},\,x^{35}y^{122},\,y^{157})$,  
the smallest known degree in \(k[x,y]\), where the equality fails as $\reg\RR(I)=21>\reg\FF(I)=20$.
A sufficient condition for $\reg\RR(I)>\reg\FF(I)$ was given in \cite[Theorem~3.1]{Tr} and problem for determining  the relationship between the two regularities was posed for monomial ideals in two variables \cite[Remark~3.4]{Tr}.

In this paper we study the relationship between $\reg\RR(I)$ and $\reg\FF(I)$, for monomial ideals $I\subseteq R=k[x,y]$ for monomial ideals $I\subseteq R=k[x,y]$ generated in single degree $d$ and containing both $x^d$ and $y^d$; Our aim  is to determine the ideals for which \eqref{EU} holds and find a measure of failure when the equality \eqref{EU} does not hold.  
We write
\[
I=(x^{s}y^{d-s}:\ s\in S)\text{ with } \{0,d\}\subseteq S\subseteq\{0,1,\dots,d\}.
\]
Let $T=\{d-S\}$. In this case the fiber cone $\FF(I)\cong k[x^sy^{d-s}:\ s\in S]$ is the homogeneous coordinate ring of the projective monomial curve
\[
C_S=\big\{[s^{d-a}t^{a}]_{a\in S}\big\}\subseteq\mathbb P^{|S|-1},
\]
which is a projection of the rational normal curve of degree $d$. Projective monomial curves are among the most studied objects in commutative algebra and algebraic geometry, since many properties of projective varieties can be tested on them by combinatorial means. For their Cohen--Macaulay and Buchsbaum properties see \cite{Gr,Sch,GSW,CN,BSV,Tr84,TH}, and for their regularity see \cite{GLP,EG,Lv,HHS,Ni12,Ni14,LT,DS}. 

After a harmless reduction, Section \ref{setup},  we may assume that $\gcd(S)=1$. We write $\Sigma=\langle S\rangle$ and $\Th=\langle T\rangle$ for numerical semigroups \cite{RA,RGS}, with Frobenius numbers $\phi_S$ and $\phi_T$. For $n\ge1$, we put
\[
D_n=\Sigma\cap(nd-\Th)=\{u\in\Sigma:\ nd-u\in\Th\}.
\]
We call $n$ a \emph{split level} of $I$ if some integer interval $[a,b]\subseteq[0,nd]$ meets both $\Sigma$ and $nd-\Th$ but does not meet $D_n$, and we let $M(I)$ be the largest split level ($M(I)=0$ if there is none). In (Lemma~\ref{window}), we describe the Ratliff-Rush closure of $I^n$ by certain integer intervals and then we obtain the following formula.

\begin{thmA}[Theorem~\ref{main}] We have 
$\reg\RR(I)=\reg\GG(I)=\max\{\reg\FF(I),\,M(I)+1\}$. In particular, \eqref{EU} holds if and only if $I$ has no split level $n\ge\reg\FF(I)$.
\end{thmA}

The local cohomology modules of the fiber cone are described in the same language. The following is a reformulation of the classical computation in case of affine semigroup rings \cite{GSW,TH}. Here $H^1_{\FF_+}(\FF(I))$ is the Hartshorne-Rao module of $C_S$.

\begin{thmB}[Theorem~\ref{lc}]
For every $n\in\ZZ$,
\[
\dim_k H^1_{\FF_+}(\FF(I))_n=|D_n\setminus nS|,\qquad
\dim_k H^2_{\FF_+}(\FF(I))_n=|\{u\in\ZZ:\ u\notin\Sigma,\ nd-u\notin\Th\}|.
\]
\end{thmB}

The following theorem shows that the split levels of $I$ are controlled by the Frobenius numbers $\phi_S$ and $\phi_T$.

\begin{thmC}[Theorems~\ref{bound}, \ref{frob} and Corollary~\ref{positive}]
If $\Sigma=\NN$ or $\Th=\NN$, then $\reg\RR(I)=\reg\FF(I)$. Assume $\Sigma\ne\NN$ and $\Th\ne\NN$.
\begin{enumerate}[label=\textup{(\roman*)}]
\item A split level $n$ satisfies $nd\le\phi_S+\phi_T+1$; consequently
\[
\reg\RR(I)\le\max\Big\{\reg\FF(I),\ \Big\lfloor\frac{\phi_S+\phi_T+1}{d}\Big\rfloor+1\Big\}.
\]
\item If $d\mid\phi_S+\phi_T+1$, then $\reg\RR(I)=\max\{\reg\FF(I),\,(\phi_S+\phi_T+1)/d+1\}$.
\item If $\phi_S-1\in\Sigma$, $\phi_T-1\in\Th$ and $d\mid\phi_S+\phi_T-1$, then $\reg\RR(I)=\max\{\reg\FF(I),\,(\phi_S+\phi_T-1)/d+1\}$.
\item If $d\mid\phi_S+\phi_T$, then $\reg\RR(I)=\reg\FF(I)$.
\end{enumerate}
\end{thmC} 
If $x^{d-1}y\in I$, then $1\in T$ and hence $\Th=\NN$. So the first statement of Theorem~C recovers the theorem of Rossi, Trung and Trung \cite[Theorem~4.4]{RTT}. 

Noatbly, Trung's counterexample satisfies $\reg\RR(I)=\reg\FF(I)+1=r_J(I)+1$, where $r_J(I)$ denotes the reduction number of $I$ with respect to $J=(x^d,y^d)$. 
 We give a family of counterexamples where  $\reg\RR(I)-\reg\FF(I)=1$.
\begin{thmE}[Theorem~\ref{family}]
For every $j\ge3$ the ideal
\[
I_j=\big(x^{70j+17},\ x^{56j+14}y^{14j+3},\ x^{20j+5}y^{50j+12},\ y^{70j+17}\big)
\]
has Cohen--Macaulay fiber cone, $r_J(I_j)=\reg\FF(I_j)=5j+10$ and $\reg\RR(I_j)=\reg\GG(I_j)=5j+11$.
\end{thmE}
However, when \eqref{EU} fails, it is not true that the difference $\reg\RR(I)-\reg\FF(I)$ is always $1$. We discuss the following examples in this context. 

\begin{exD}[Examples~\ref{ex257} and \ref{ex1293}]
Let $J=(x^d,y^d)$.
\begin{enumerate}[label=\textup{(\roman*)}]
\item For $I=(x^{257},x^{180}y^{77},x^{70}y^{187},y^{257})$ one has $r_J(I)=\reg\FF(I)=26$ and $\reg\RR(I)=\reg\GG(I)=28$.
\item For $I=(x^{1293},x^{1150}y^{143},x^{400}y^{893},y^{1293})$ one has $r_J(I)=\reg\FF(I)=72$ and $\reg\RR(I)=\reg\GG(I)=75$.
\end{enumerate}
\end{exD}

The interval description of $\rt{I^n}$, on which the notion of split levels is based, extends to the colon ideals $I^{n+1}:I$, and this allows us to answer two related questions. Let $(A,\mathfrak m)$ be a two-dimensional regular local ring, $I$ an $\mathfrak m$-primary ideal and $J$ a minimal reduction of $I$. 
Rossi, Trung and Trung \cite[Remark~2.5]{RTT} asked whether the following equality holds: 
\[
\reg\RR(I)=\min\{n\ge r_J(I):\ I^{n+1}:I=I^n\}.
\]
Miranda-Neto and Queiroz proved that the answer is positive if the colon condition is required for all large powers, namely
\[
\reg\RR(I)=\min\{n\ge r_J(I):\ I^{m+1}:I=I^m\ \text{for all}\ m\ge n\}
\]
\cite[Theorem~3.11]{MNQ}, and that it is positive whenever $s^*(I)\le r_J(I)+1$ \cite[Corollary~3.13]{MNQ}, where
\[
s^*(I)=\min\{n:\ \rt{I^m}=I^m\ \text{for all}\ m\ge n\}
\]
is the Ratliff--Rush index of $I$. They then asked whether $s^*(I)\le r_J(I)+1$ always holds \cite[Question~3.14]{MNQ}. We answer both questions negatively.

\begin{exF}[Example~\ref{rttcounter}]
Let $I=(x^{28},x^{24}y^{4},x^{3}y^{25},y^{28})$ and $J=(x^{28},y^{28})$. Then $\reg\RR(I)=\reg\FF(I)=11$ and
\[
\min\{n\ge r_J(I):\ I^{n+1}:I=I^n\}=9<\reg\RR(I),\qquad s^*(I)=11=r_J(I)+2 .
\]
\end{exF}

The paper is organized as follows. In Section~\ref{setup} we fix the notation and describe $I^n$ and $\rt{I^n}$ by intervals. In Section~\ref{mainsec} we prove Theorems~A and~B. In Section~\ref{frobsec} we bound split levels in terms of Frobenius numbers and prove Theorem~C. In Section~\ref{necessary} we give necessary conditions for $\reg\RR(I)>\reg\FF(I)$. In Section~\ref{rttq} we establish Example~F, which answers the questions of Rossi, Trung and Trung and of Miranda-Neto and Queiroz. In Section~\ref{examples} we construct two ideals with $\reg\RR(I)-\reg\FF(I)=2$ and $3$, which establish Example~D. In Section~\ref{familysec} we construct an infinite family of ideals that do not satisfy \eqref{EU} and prove Theorem~E. Finally, in Section~\ref{comp} we state the following two conjectures, which are supported by our computations.

\begin{conA}[Conjecture~\ref{conjCM}]
Let $I\subset k[x,y]$ be an $(x,y)$-primary monomial ideal generated in single degree. If $\FF(I)$ is not Cohen--Macaulay, then $\reg\RR(I)=\reg\FF(I)$.
\end{conA}

\begin{conB}[Conjecture~\ref{conjgap}]
For every integer $m\ge0$, there is an $(x,y)$-primary monomial ideal $I\subset k[x,y]$ generated in single degree such that $\reg\RR(I)-\reg\FF(I)=m$.
\end{conB}
Some finite computations were done with Macaulay2 \cite{M2}; the code is included in the text.

\section{Preliminaries}\label{setup}

In this section we fix the notation and establish the key lemmas that will be needed for the main theorems of this paper.

Throughout the paper, $\NN=\{0,1,2,\dots\}$ denotes the set of nonnegative integers, and $I$ denotes an ideal of $k[x,y]$ generated by monomials of degree $d$ and containing $x^d$ and $y^d$. We write
\[
I=(x^sy^{d-s}:\ s\in S),\qquad\text{where } \{0,d\}\subseteq S\subseteq\{0,1,\dots,d\}\ \text{ and }\ |S|\ge3 .
\]
Let
\[
T=\{d-s:\ s\in S\},\qquad \Sigma=\langle S\rangle,\qquad \Th=\langle T\rangle .
\]
Thus $S$ and $T$ are the sets of $x$- and $y$-exponents of the generators of $I$, and $\Sigma$, $\Th$ are the submonoids of $\NN$ they generate.

For $n\ge1$ let $nS$ be the \emph{$n$-fold sumset}
\[
nS=\{s_1+\dots+s_n:\ s_i\in S\},
\]
and put $0S=\{0\}$; the sumsets $nT$ are defined in the same way. Since $0\in S$, we have $nS\subseteq(n+1)S$ for all $n\ge0$, so $\Sigma=\bigcup_{n\ge0}nS$ is an increasing union. Similarly $\Th=\bigcup_{n\ge0}nT$, and since $(d-s_1)+\dots+(d-s_n)=nd-(s_1+\dots+s_n)$, we have
\[
nT=nd-nS\qquad\text{for all } n\ge0 .
\]

For integers $a,b$, the \emph{integer interval} $[a,b]$ is the set $\{a,a+1,\dots,b\}$; it is empty if $a>b$.
\begin{remark}\label{gcd}
Let $g=\gcd(S)$; since $d\in S$, $g$ divides $d$. Put $R'=k[x^g,y^g]\subseteq R=k[x,y]$. If $g>1$, then $I=I'R$, where $I'$ is the ideal of $R'$ generated by the monomials $(x^g)^{s/g}(y^g)^{(d-s)/g}$, $s\in S$; that is, $I'$ has exponent set $S/g=\{s/g:\ s\in S\}$ in degree $d/g$ with respect to the variables $x^g,y^g$. Since $R$ is a free graded $R'$-module, we have
\[
\RR(I)\cong\RR(I')\otimes_{R'}R,\qquad \GG(I)\cong\GG(I')\otimes_{R'}R,\qquad \FF(I)\cong\FF(I'),
\]
and local cohomology with respect to the ideal of elements of positive degree commutes with this flat base change. Hence $\reg\RR(I)=\reg\RR(I')$, $\reg\GG(I)=\reg\GG(I')$ and $\reg\FF(I)=\reg\FF(I')$. Therefore we may, and do, assume from now on that $\gcd(S)=1$. This is equivalent to $\gcd(T)=1$.
\end{remark}
Under this assumption $\Sigma$ and $\Th$ are numerical semigroups, that is, their complements in $\NN$ are finite, and we denote their Frobenius numbers by
\[
\phi_S=\max(\ZZ\setminus\Sigma),\qquad \phi_T=\max(\ZZ\setminus\Th).
\]
In particular $\phi_S=-1$ if $\Sigma=\NN$, and $\phi_T=-1$ if $\Th=\NN$.

\subsection*{Split levels}
For each integer $n\ge1$ put
\[
D_n=\Sigma\cap(nd-\Th)=\{u\in\Sigma:\ nd-u\in\Th\}.
\]
Since the elements of $\Sigma$ and of $\Th$ are non-negative, we have $D_n\subseteq[0,nd]$.

\begin{definition}\label{splitdef}
Let $n\ge1$. We call $n$ a \emph{split level} of $I$ if some integer interval $[a,b]\subseteq[0,nd]$ meets both $\Sigma$ and $nd-\Th$ but does not meet $D_n$. We denote by $M(I)$ the largest split level of $I$; if $I$ has no split level, we set $M(I)=0$.
\end{definition}

The largest split level exists, because the set of split levels is finite (Theorem~\ref{bound}).

\begin{example}\label{exsplit}
Let $d=10$ and $S=\{0,3,7,10\}$, so $I=(y^{10},x^3y^7,x^7y^3,x^{10})$. Here $T=\{10,7,3,0\}=S$, and
\[
\Sigma=\Th=\langle3,7\rangle=\NN\setminus\{1,2,4,5,8,11\}.
\]
Take $n=2$, so $nd=20$. An integer $u\in[0,20]$ lies in $20-\Th$ if and only if $20-u\in\Th$; hence
\[
\begin{aligned}
\Sigma\cap[0,20]&=\{0,3,6,7,9,10,12,13,\dots,20\},\\
(20-\Th)\cap[0,20]&=\{0,1,\dots,8,10,11,13,14,17,20\},
\end{aligned}
\]
and therefore $D_2=\{0,3,6,7,10,13,14,17,20\}$. The interval $[8,9]$ meets $20-\Th$ (at $8$, since $12\in\Th$) and meets $\Sigma$ (at $9$), but $8\notin\Sigma$ and $9\notin 20-\Th$ (since $11\notin\Th$), so $[8,9]\cap D_2=\emptyset$. Thus $2$ is a split level of $I$.

Similarly, for $n=1$ the interval $[4,6]$ meets $10-\Th$ at $4$ and $\Sigma$ at $6$, but does not meet $D_1=\{0,3,7,10\}$; so $1$ is also a split level. 

\end{example}

\begin{example}\label{exnosplit}
If $1\in S$, then $\Sigma=\NN$, so $D_n=(nd-\Th)\cap[0,nd]$. If an interval $[a,b]\subseteq[0,nd]$ meets $nd-\Th$, say at $u$, then $u\in[0,nd]\subseteq\Sigma$, so $u\in D_n$. Hence no $n$ is a split level, and thus $M(I)=0$. 
\end{example}

\subsection*{The reduction number}
Let $J=(x^d,y^d)\subseteq I$. Then $J$ is a \emph{reduction} of $I$, that is, $I^{n+1}=JI^n$ for some $n\ge0$.

If $I^{n+1}=JI^n$, then $I^{n+2}=I\cdot JI^n=JI^{n+1}$, and so on; thus $I^{m+1}=JI^m$ for all $m\ge n$. The smallest $n\ge0$ with $I^{n+1}=JI^n$ is called the \emph{reduction number} of $I$ with respect to $J$ and is denoted by $r_J(I)$.

The minimal generators of $I^n$ are the monomials $x^uy^{nd-u}$ with $u\in nS$, since a product of $n$ generators of $I$ is
\[
x^{s_1}y^{d-s_1}\cdots x^{s_n}y^{d-s_n}=x^{u}y^{nd-u},\qquad u=s_1+\dots+s_n\in nS .
\]
Multiplying these by $x^d$ and $y^d$, we see that $JI^n$ is generated by the monomials $x^vy^{(n+1)d-v}$ with $v\in nS\cup(nS+d)$. Hence $I^{n+1}=JI^n$ if and only if $(n+1)S=nS\cup(nS+d)$, and so
\[
r_J(I)=\min\{n\ge0:\ (n+1)S=nS\cup(nS+d)\}.
\]
Put $r=r_J(I)$. Multiplying $I^{r+1}=JI^r$ by powers of $I$, we get
\begin{equation}\label{stable}
I^{r+m}=J^mI^r\qquad\text{for all } m\ge0.
\end{equation}

The \emph{Ratliff--Rush closure} of $I^n$ is
\[
\rt{I^n}=\bigcup_{t\ge0}\big(I^{n+t}:I^t\big).
\]
The next lemma shows that $I^t$ may be replaced by the smaller ideal $(x^{td},y^{td})$.

\begin{lemma}\label{RRlemma}
For every $n\ge0$,
\begin{equation}\label{RRform}
\rt{I^n}=\bigcup_{t\ge0}\big(I^{n+t}:J^t\big)=\bigcup_{t\ge0}\big(I^{n+t}:(x^{td},y^{td})\big).
\end{equation}
\end{lemma}

\begin{proof}
For every $t\ge0$ we have $(x^{td},y^{td})\subseteq J^t\subseteq I^t$. Hence
\[
I^{n+t}:I^t\ \subseteq\ I^{n+t}:J^t\ \subseteq\ I^{n+t}:(x^{td},y^{td}),
\]
and taking the union over $t\ge0$ gives
\[
\rt{I^n}\ \subseteq\ \bigcup_{t\ge0}\big(I^{n+t}:J^t\big)\ \subseteq\ \bigcup_{t\ge0}\big(I^{n+t}:(x^{td},y^{td})\big).
\] So it is enough to show that
\[
\bigcup_{t\ge0}\big(I^{n+t}:(x^{td},y^{td})\big)\ \subseteq\ \rt{I^n}.
\]
If $fJ^t\subseteq I^{n+t}$, then by \eqref{stable}, $fI^{t+r}=fJ^tI^r\subseteq I^{n+t+r}$, so $f\in\rt{I^n}$.

Now let $f(x^{td},y^{td})\subseteq I^{n+t}$ with $t\ge1$. Every generator $x^{id}y^{jd}$ of $J^{2t-1}$ has $i+j=2t-1$, so $i\ge t$ or $j\ge t$; hence $J^{2t-1}\subseteq(x^{td},y^{td})J^{t-1}$. Therefore $fJ^{2t-1}\subseteq I^{n+t}J^{t-1}\subseteq I^{n+2t-1}$, and $f\in\rt{I^n}$ by the previous case.
\end{proof}

\begin{lemma}\label{window}
Let $n\ge1$ and $p,q\in\NN$, and put $W=[nd-q,p]$. Then
\begin{enumerate}[label=\textup{(\alph*)}]
\item $x^py^q\in I^n$ if and only if $W\cap nS\neq\emptyset$;
\item $x^py^q\in\rt{I^n}$ if and only if $W\cap\Sigma\ne\emptyset$ and $W\cap(nd-\Th)\neq\emptyset$.
\end{enumerate}
\end{lemma}

\begin{proof}
(a) Since $I^n$ is a monomial ideal with minimal generators $x^uy^{nd-u}$, $u\in nS$, we have $x^py^q\in I^n$ if and only if $x^uy^{nd-u}$ divides $x^py^q$ for some $u\in nS$, that is, $u\le p$ and $nd-u\le q$. This means $nd-q\le u\le p$, that is, $u\in W$.

(b) By Lemma~\ref{RRlemma}, $x^py^q\in\rt{I^n}$ if and only if there is $t\in\NN$ such that
\[
x^{p+td}y^q\in I^{n+t}\quad\text{and}\quad x^py^{q+td}\in I^{n+t}.
\] 
We apply part (a) to each of these monomials.
\begin{enumerate}[label=\textup{(\roman*)}]
\item  $x^py^{q+td}\in I^{n+t}$ if and only if $(n+t)S$ meets the interval $[(n+t)d-(q+td),\,p]=[nd-q,p]=W$.
\item  $x^{p+td}y^q\in I^{n+t}$ if and only if some $w\in(n+t)S$ satisfies $(n+t)d-q\le w\le p+td$. Writing $v=(n+t)d-w$, we have $v\in(n+t)T$ and $nd-p\le v\le q$. So this condition says that $(n+t)T$ meets $[nd-p,q]$.
\end{enumerate}
Since $0\in S$ and $0\in T$, the sumsets $(n+t)S$ and $(n+t)T$ increase with $t$. Hence, if (i) holds for some $t_1$ and (ii) holds for some $t_2$, then both (i) and (ii) hold for $t=\max\{t_1,t_2\}$.
Moreover, the union of the sets $(n+t)S$ over $t\ge0$ is $\Sigma$, and the union of the sets $(n+t)T$ is $\Th$. Therefore
\[
x^py^q\in\rt{I^n}\iff \Sigma\cap W\neq\emptyset\ \text{ and }\ \Th\cap[nd-p,q]\neq\emptyset .
\]
Finally, $v\in\Th\cap[nd-p,q]$ if and only if $u=nd-v$ lies in $(nd-\Th)\cap[nd-q,p]$. So $\Th\cap[nd-p,q]\neq\emptyset$ if and only if $(nd-\Th)\cap W\neq\emptyset$.
\end{proof}

Since $nS\subseteq\Sigma$ and $nd-nS=nT\subseteq\Th$, we have $nS\subseteq D_n$. Moreover $D_n\subseteq[0,nd]$, because the elements of $\Sigma$ and $\Th$ are non-negative. Thus
\[
nS\subseteq D_n\subseteq[0,nd].
\]

\begin{proposition}\label{criteria}
Let $n\ge1$.
\begin{enumerate}[label=\textup{(\alph*)}]
\item $(\rt{I^n})_{nd}=(I^n)_{nd}$ if and only if $nS=D_n$.
\item $\rt{I^n}=I^n$ if and only if every interval $[a,b]\subseteq[0,nd]$ meeting both $\Sigma$ and $nd-\Th$ meets $nS$.
\item If $[a,b]\subseteq[0,nd]$ meets $\Sigma$ and $nd-\Th$ but not $D_n$, then $x^by^{nd-a}\in\rt{I^n}\setminus I^n$.
\item If $nS=D_n$, then $\rt{I^n}=I^n$ if and only if $n$ is not a split level.
\end{enumerate}
\end{proposition}

\begin{proof}
The ideals $I^n\subseteq\rt{I^n}$ are monomial ideals, so they are equal if and only if they contain the same monomials $x^py^q$, $p,q\in\NN$. We use two facts.
\begin{enumerate}[label=\textup{(\roman*)}]
\item If $p\ge nd$ or $q\ge nd$, then $x^py^q\in I^n$, since $x^{nd}$ and $y^{nd}$ lie in $I^n$ (because $0,nd\in nS$).
\item If $0\le p,q\le nd$, then $[nd-q,p]\subseteq[0,nd]$. Conversely, every interval $[a,b]\subseteq[0,nd]$ is of this form, with $p=b$ and $q=nd-a$. Moreover, $x^py^q$ has degree $nd$ exactly when $p=nd-q$, that is, when $[nd-q,p]=\{p\}$ is a single point.
\end{enumerate}

(a) A monomial of degree $nd$ is $x^uy^{nd-u}$ with $0\le u\le nd$. By Lemma~\ref{window}, $x^uy^{nd-u}\in I^n$ if and only if $u\in nS$, and $x^uy^{nd-u}\in\rt{I^n}$ if and only if $u\in\Sigma\cap(nd-\Th)=D_n$. Hence $(\rt{I^n})_{nd}=(I^n)_{nd}$ if and only if $nS=D_n$.

(b) We have $\rt{I^n}=I^n$ if and only if every monomial $x^py^q\in\rt{I^n}$ lies in $I^n$. By fact (i), only the monomials with $0\le p,q\le nd$ need to be checked. By Lemma~\ref{window}, this means that whenever $[nd-q,p]$ meets $\Sigma$ and $nd-\Th$, it meets $nS$. By fact (ii), the intervals $[nd-q,p]$ are exactly the intervals $[a,b]\subseteq[0,nd]$, which gives (b).

(c) Put $p=b$ and $q=nd-a$, so that $x^py^q=x^by^{nd-a}$ and its interval is $[a,b]$. Since $[a,b]$ meets $\Sigma$ and $nd-\Th$, Lemma~\ref{window}(b) gives $x^by^{nd-a}\in\rt{I^n}$. Since $[a,b]$ does not meet $D_n$, and $nS\subseteq D_n$, it does not meet $nS$; so $x^by^{nd-a}\notin I^n$ by Lemma~\ref{window}(a).

(d) If $nS=D_n$, then an interval meets $nS$ if and only if it meets $D_n$. So the condition in (b) says that no interval $[a,b]\subseteq[0,nd]$ meets $\Sigma$ and $nd-\Th$ without meeting $D_n$, that is, $n$ is not a split level.
\end{proof}

Split levels can be detected by looking at neighbouring elements. For $n\ge1$ put
\[
A_n=\big(\Sigma\setminus(nd-\Th)\big)\cap[0,nd],\qquad
B_n=\big((nd-\Th)\setminus\Sigma\big)\cap[0,nd].
\]
Thus $A_n$ consists of the integers $u\in[0,nd]$ with $u\in\Sigma$ and $nd-u\notin\Th$, and $B_n$ consists of the integers $u\in[0,nd]$ with $u\notin\Sigma$ and $nd-u\in\Th$. Since $D_n=\Sigma\cap(nd-\Th)\subseteq[0,nd]$, we have a disjoint union
\begin{equation}\label{ABD}
\big(\Sigma\cup(nd-\Th)\big)\cap[0,nd]=A_n\sqcup B_n\sqcup D_n .
\end{equation}

\begin{lemma}\label{adjacent}
Let $n\ge1$. Then $n$ is a split level if and only if there are integers $0\le u<v\le nd$ such that
\begin{enumerate}[label=\textup{(\roman*)}]
\item either $u\in A_n$ and $v\in B_n$, or $u\in B_n$ and $v\in A_n$; and
\item no integer $w$ with $u<w<v$ lies in $\Sigma\cup(nd-\Th)$.
\end{enumerate}
\end{lemma}

\begin{proof}
Suppose $u<v$ satisfy (i) and (ii), and consider the interval $[u,v]\subseteq[0,nd]$. By (i), one of $u,v$ lies in $A_n\subseteq\Sigma$ and the other lies in $B_n\subseteq nd-\Th$, so $[u,v]$ meets both $\Sigma$ and $nd-\Th$. By (ii), the only elements of $[u,v]$ in $\Sigma\cup(nd-\Th)$ are $u$ and $v$, and neither lies in $D_n$ by \eqref{ABD}. Since $D_n\subseteq\Sigma\cup(nd-\Th)$, the interval $[u,v]$ does not meet $D_n$. Hence $n$ is a split level.

Conversely, let $[a,b]\subseteq[0,nd]$ meet $\Sigma$ and $nd-\Th$ but not $D_n$. Choose $\alpha\in[a,b]\cap\Sigma$ and $\beta\in[a,b]\cap(nd-\Th)$. Since $[a,b]\cap D_n=\emptyset$, \eqref{ABD} gives $\alpha\in A_n$ and $\beta\in B_n$; in particular $\alpha\neq\beta$.

Assume first that $\alpha<\beta$. The set $B_n\cap(\alpha,\beta]$ is finite and contains $\beta$, so we may put
\[
v=\min\big(B_n\cap(\alpha,\beta]\big).
\]
The set $A_n\cap[\alpha,v)$ is finite and contains $\alpha$, so we may put
\[
u=\max\big(A_n\cap[\alpha,v)\big).
\]
Then $u\in A_n$, $v\in B_n$ and $a\le\alpha\le u<v\le\beta\le b$, so (i) holds. Suppose an integer $w$ with $u<w<v$ lies in $\Sigma\cup(nd-\Th)$. Since $w\in[a,b]$ and $[a,b]\cap D_n=\emptyset$, \eqref{ABD} gives $w\in A_n$ or $w\in B_n$.
\begin{itemize}
\item If $w\in A_n$, then $w\in A_n\cap[\alpha,v)$ and $w>u$, contradicting the choice of $u$.
\item If $w\in B_n$, then $w\in B_n\cap(\alpha,\beta]$ and $w<v$, contradicting the choice of $v$.
\end{itemize}
Hence (ii) holds.

If $\beta<\alpha$, the same argument with the roles of $A_n$ and $B_n$ interchanged gives $v=\min\big(A_n\cap(\beta,\alpha]\big)$ and $u=\max\big(B_n\cap[\beta,v)\big)$, with $u\in B_n$, $v\in A_n$ and (ii). In both cases $n$ satisfies (i) and (ii).
\end{proof}

\section{The main formula and the local cohomology of the fiber cone}\label{mainsec}
We use the following results of Rossi, Trung and Trung. The polynomial ring $k[x,y]$ is a two-dimensional Cohen--Macaulay (hence Buchsbaum) standard graded algebra with positive depth, and $I$ is not a parameter ideal since $|S|\ge3$.

\begin{theorem}[\cite{RTT}]\label{RTTfacts}
\begin{enumerate}[label=\textup{(\roman*)}]
\item \cite[Theorem~2.4]{RTT} $\reg\RR(I)=\min\{n\ge r_J(I): \rt{I^n}=I^n\}$.
\item \cite[Theorem~3.8]{RTT} $\reg\FF(I)=\min\{n\ge r_J(I):(\rt{I^n})_{nd}=(I^n)_{nd}\}$.
\item \cite[Proposition~2.1]{RTT} $\rt{I^n}=I^n$ for all $n\ge\max\{\reg\RR(I),1\}$.
\item \cite[Lemma~3.7]{RTT} $(\rt{I^n})_{nd}=(I^n)_{nd}$ for all $n\ge\max\{\reg\FF(I),1\}$.
\item \cite[\S1]{EU}, \cite[Theorems~1.3, 3.2]{RTT} $\reg\GG(I)=\reg\RR(I)\ge\reg\FF(I)\ge r_J(I)$.
\end{enumerate}
\end{theorem}
\begin{theorem}\label{main}
The set of split levels of $I$ is finite, and
\[
\reg\RR(I)=\reg\GG(I)=\max\{\reg\FF(I),\ M(I)+1\}.
\]
Consequently $\reg\RR(I)=\reg\FF(I)$ if and only if $I$ has no split level $n\ge\reg\FF(I)$.
\end{theorem}
\begin{proof}
By Theorem~\ref{bound} below, every split level $n$ satisfies $nd\le\phi_S+\phi_T+1$, that is, $n\le(\phi_S+\phi_T+1)/d$. Hence there are only finitely many split levels, and $M(I)$ is well defined. Put
\[
m=\max\{\reg\FF(I),\ M(I)+1\}.
\]
By Theorem~\ref{RTTfacts}(v), $\reg\GG(I)=\reg\RR(I)$, so it suffices to show that $\reg\RR(I)=m$.
\begin{claim}
 $\reg\RR(I)\ge m$.
 \begin{proof}[Proof of the Claim]
 By Theorem~\ref{RTTfacts}(v), $\reg\RR(I)\ge\reg\FF(I)$. It remains to show $\reg\RR(I)\ge M(I)+1$. If $M(I)=0$, this holds because $\reg\RR(I)\ge\reg\FF(I)\ge r_J(I)\ge1$; here $r_J(I)\ge1$ since $I\neq J$ (as $|S|\ge3$). If $M(I)\ge1$, let $n=M(I)$. Since $n$ is a split level, Proposition~\ref{criteria}(c) gives $\rt{I^n}\neq I^n$. By Theorem~\ref{RTTfacts}(iii), $\rt{I^n}=I^n$ for all $n\ge\max\{\reg\RR(I),1\}$; since $n\ge1$, this forces $n<\reg\RR(I)$, that is, $\reg\RR(I)\ge M(I)+1$.
 \end{proof}
 \end{claim}
\begin{claim}{$\reg\RR(I)\le m$.} 
\begin{proof}[Proof of Claim]
We have $m\ge\reg\FF(I)\ge r_J(I)$ by Theorem~\ref{RTTfacts}(v), and $m\ge M(I)+1\ge1$.
\begin{itemize}
\item Since $m\ge\max\{\reg\FF(I),1\}$, Theorem~\ref{RTTfacts}(iv) gives $(\rt{I^m})_{md}=(I^m)_{md}$, and hence $mS=D_m$ by Proposition~\ref{criteria}(a).
\item Since $m>M(I)$ and $M(I)$ is the largest split level, $m$ is not a split level.
\end{itemize}
By Proposition~\ref{criteria}(d), these two facts give $\rt{I^m}=I^m$. Since $m\ge r_J(I)$, Theorem~\ref{RTTfacts}(i) gives $\reg\RR(I)\le m$.
\end{proof}
\end{claim}
By Claims 1 and 2, $\reg\RR(I)=\reg\GG(I)=m$.

Finally, $\reg\RR(I)=\reg\FF(I)$ if and only if $M(I)+1\le\reg\FF(I)$, that is, $M(I)<\reg\FF(I)$. Since $M(I)$ is the largest split level, this holds if and only if $I$ has no split level $n\ge\reg\FF(I)$.
\end{proof}

Next we compute the local cohomology of $\FF=\FF(I)$. Since $I$ is generated in degree $d$, we have $\FF(I)=\bigoplus_{n\ge0}I^n/\mathfrak mI^n\cong k[I_dt]\subseteq\RR(I)$. As the minimal generators of $I^n$ are the monomials $x^uy^{nd-u}$ with $u\in nS$ (see \S\ref{setup}), a $k$-basis of $\FF$ is given by the monomials $x^uy^{nd-u}t^n$ with $n\ge0$ and $u\in nS$. We identify the monomial $x^uy^{nd-u}t^n$ with the pair $(n,u)\in\ZZ^2$; multiplication of monomials corresponds to addition of pairs. Then $\FF$ is the semigroup ring of the affine semigroup
\[
Q=\{(n,u):\ n\ge0,\ u\in nS\}\subseteq\ZZ^2,
\]
graded by $n$.

\begin{theorem}\label{lc}
For every $n\in\ZZ$,
\[
H^1_{\FF_+}(\FF)_n\cong k^{\,D_n\setminus nS},\qquad
H^2_{\FF_+}(\FF)_n\cong k^{\,Z_n},\quad Z_n=\{u\in\ZZ: u\notin\Sigma,\ nd-u\notin\Th\},
\]
where $D_n=\emptyset$ for $n<0$, and $H^0_{\FF_+}(\FF)=0$. Hence, writing $a_i=\max\{n:H^i_{\FF_+}(\FF)_n\ne0\}$,
\[
\reg\FF(I)=\max\{a_1+1,\ a_2+2\},
\]
and $\FF(I)$ is Cohen--Macaulay if and only if $nS=D_n$ for all $n\ge0$.
\end{theorem}

\begin{proof}
\emph{Step 1:}  Put $t_1=x^dt$ and $t_2=y^dt$; they correspond to $(1,d)$ and $(1,0)$. For $s\in S$,
\[
(x^sy^{d-s}t)^d=x^{sd}y^{(d-s)d}t^d=(x^dt)^s(y^dt)^{d-s}=t_1^{\,s}t_2^{\,d-s}.
\]
So every generator of $\FF_+$ has a power in $(t_1,t_2)\FF$, hence $\sqrt{(t_1,t_2)\FF}=\FF_+$ and $H^i_{\FF_+}(\FF)=H^i_{(t_1,t_2)}(\FF)$. Hence $H^i_{\FF_+}(\FF)$ can be computed using the \v{C}ech complex on $t_1,t_2$ \cite[Theorem~3.5.6]{BH}
\[
0\to\FF\to\FF_{t_1}\oplus\FF_{t_2}\to\FF_{t_1t_2}\to0 .
\]

\emph{Step 2: } The ring $\FF\cong k[Q]$ is a subring of the Laurent polynomial ring $k[\ZZ^2]$, which has the $k$-basis $\{e_q: q\in\ZZ^2\}$ with $e_qe_{q'}=e_{q+q'}$. In $k[\ZZ^2]$ every monomial $e_q$ is a unit, with inverse $e_{-q}$. Since $\FF$ is a domain and $t_1=e_{(1,d)}$, $t_2=e_{(1,0)}$ are monomials, the localizations $\FF_{t_1}$, $\FF_{t_2}$ and $\FF_{t_1t_2}$ are the subrings of $k[\ZZ^2]$ consisting of the elements $f/t^j$, where $f\in\FF$, $j\in\NN$ and $t=t_1,t_2,t_1t_2$ respectively. Writing $f$ as a linear combination of monomials $e_q$ with $q\in Q$, we get $f/t^j$ as a linear combination of monomials $e_q/t^j=e_{q-j\deg t}$. Hence each of the four rings in the \v{C}ech complex is spanned by the monomials $e_{(n,u)}$ it contains. Multiplying by $t_2^j$ adds $(j,0)$, so $(n,u)\in\FF_{t_2}$ if and only if $(n+j,u)\in Q$ for some $j\in\NN$, that is, $u\in(n+j)S$ for some $j$. Since the sumsets increase with union $\Sigma$, this means $u\in\Sigma$. Similarly, multiplying by $t_1^j$ adds $(j,jd)$, so $(n,u)\in\FF_{t_1}$ if and only if $u+jd\in(n+j)S$ for some $j\in\NN$, that is, $(n+j)d-(u+jd)=nd-u\in(n+j)T$ for some $j$, that is, $nd-u\in\Th$.

Finally, every $(n,u)\in\ZZ^2$ lies in $\FF_{t_1t_2}$. Indeed, $(1,0)$ and $(1,d)$ are invertible there, hence so is $(0,d)=(1,d)-(1,0)$. For $s\in S$, the element $(0,s)=(1,s)-(1,0)$ lies in $\FF_{t_1t_2}$, and so does $-(0,s)=(d-1)(0,s)-s(0,d)$. Since $\gcd(S)=1$, the elements $\pm(0,s)$ give $(0,\pm1)$, and together with $\pm(1,0)$ they give all of $\ZZ^2$.

\emph{Step 3: } Denote the \v{C}ech complex by $C^\bullet$:
\[
C^0=\FF,\qquad C^1=\FF_{t_1}\oplus\FF_{t_2},\qquad C^2=\FF_{t_1t_2},
\]
with differentials $\partial^0(f)=(f,f)$ and $\partial^1(g,h)=g-h$. For $q=(n,u)\in\ZZ^2$ let $C^\bullet_q$ be the part of $C^\bullet$ spanned by the monomial $e_q$, that is,
\[
C^0_q=\FF\cap ke_q,\qquad C^1_q=(\FF_{t_1}\cap ke_q)\oplus(\FF_{t_2}\cap ke_q),\qquad C^2_q=\FF_{t_1t_2}\cap ke_q .
\]
The differentials do not mix different monomials:
\[
\partial^0(e_q)=(e_q,e_q),\qquad \partial^1(e_q,0)=e_q,\qquad \partial^1(0,e_q)=-e_q .
\]
Hence $\partial^i(C^i_q)\subseteq C^{i+1}_q$, so each $C^\bullet_q$ is a subcomplex of $C^\bullet$. Since every element of $C^i$ is a finite sum of monomials, $C^i=\bigoplus_{q\in\ZZ^2}C^i_q$ for each $i$, and therefore
\[
C^\bullet=\bigoplus_{q\in\ZZ^2}C^\bullet_q
\qquad\text{and}\qquad
H^i(C^\bullet)=\bigoplus_{q\in\ZZ^2}H^i(C^\bullet_q),
\]
because kernels and images of a direct sum of maps are the direct sums of the kernels and images. Thus the cohomology can be computed one bidegree $q=(n,u)$ at a time.

By Step 2, each of the spaces $\FF\cap ke_q$, $\FF_{t_1}\cap ke_q$, $\FF_{t_2}\cap ke_q$ is either $0$ or $ke_q$, and $\FF_{t_1t_2}\cap ke_q=ke_q$. So $C^\bullet_q$ is
\[
0\to k^{\varepsilon_0}\xrightarrow{\ f\mapsto(f,f)\ }k^{\varepsilon_1}\oplus k^{\varepsilon_2}\xrightarrow{\ (g,h)\mapsto g-h\ }k\to 0,
\]
\[
\varepsilon_0=[n\ge0,\ u\in nS],\qquad \varepsilon_1=[nd-u\in\Th],\qquad \varepsilon_2=[u\in\Sigma],
\]
where $[\cdot]\in\{0,1\}$ is $1$ if the condition holds and $0$ otherwise. Since $\FF\subseteq\FF_{t_1}$ and $\FF\subseteq\FF_{t_2}$, we have $\varepsilon_0\le\varepsilon_1\varepsilon_2$.

\emph{Step 4: the cases.}
\begin{itemize}
\item $\varepsilon_1=\varepsilon_2=0$: the complex is $0\to0\to0\to k\to0$, so $H^2=k$ and $H^0=H^1=0$.
\item exactly one of $\varepsilon_1,\varepsilon_2$ is $1$: then $\varepsilon_0=0$, the map $k\to k$ is an isomorphism, and all cohomology vanishes.
\item $\varepsilon_0=\varepsilon_1=\varepsilon_2=1$: the complex $0\to k\to k^2\to k\to0$ is exact, so all cohomology vanishes.
\item $\varepsilon_1=\varepsilon_2=1$ and $\varepsilon_0=0$: the map $k^2\to k$ is onto with kernel $\{(g,g)\}\cong k$, so $H^1=k$ and $H^0=H^2=0$.
\end{itemize}
Thus $H^0=0$ in every bidegree; $H^1$ is nonzero in bidegree $(n,u)$ exactly when $u\in\Sigma$, $nd-u\in\Th$ and $u\notin nS$ (with $n\ge0$), that is, $u\in D_n\setminus nS$; and $H^2$ is nonzero exactly when $u\notin\Sigma$ and $nd-u\notin\Th$, that is, $u\in Z_n$. For $n<0$ no $u$ satisfies both $u\ge0$ and $nd-u\ge0$, so $H^1_{\FF_+}(\FF)_n=0$, in accordance with $D_n=\emptyset$.

\emph{Step 5: } Summing over $u$ gives the formulas for $H^1_{\FF_+}(\FF)_n$ and $H^2_{\FF_+}(\FF)_n$. These are finite-dimensional: $D_n\subseteq[0,nd]$, and if $u\in Z_n$ then $u\le\phi_S$ and $nd-u\le\phi_T$, so $Z_n\subseteq[nd-\phi_T,\phi_S]$. Since $\dim\FF=2$ and $H^0_{\FF_+}(\FF)=0$, the definition of regularity gives $\reg\FF(I)=\max\{a_1+1,a_2+2\}$. Finally, $\FF$ is a two-dimensional domain with $H^0_{\FF_+}(\FF)=0$, so it is Cohen--Macaulay if and only if $H^1_{\FF_+}(\FF)=0$, that is, if and only if $D_n\setminus nS=\emptyset$ for all $n\ge0$. Since $nS\subseteq D_n$, this means $nS=D_n$ for all $n\ge0$.
\end{proof}
Combining Theorems~\ref{main} and~\ref{lc}, we obtain the following.

\begin{corollary}\label{fullformula}
$\reg\RR(I)=\max\{a_1+1,\ a_2+2,\ M(I)+1\}$, where
$a_1=\max\{n: nS\ne D_n\}$, $a_2=\max\{n:Z_n\neq\emptyset\}$, and $M(I)$ is the largest split level.
If $\FF(I)$ is Cohen--Macaulay, then $\reg\FF(I)=a_2+2$ and \eqref{EU} holds if and only if $M(I)\le a_2+1$.
\end{corollary}

\section{Split levels and Frobenius numbers}\label{frobsec}

In this section we show that split levels can only occur at levels $n$ with $nd\le\phi_S+\phi_T+1$. Recall that $\phi_S=\max(\ZZ\setminus\Sigma)$ and $\phi_T=\max(\ZZ\setminus\Th)$, so that
\begin{equation}\label{frobfact}
w\notin\Sigma\ \Longrightarrow\ w\le\phi_S,\qquad w\notin\Th\ \Longrightarrow\ w\le\phi_T\qquad(w\in\ZZ),
\end{equation}
and that $\phi_S+1+\NN\subseteq\Sigma$, $\phi_T+1+\NN\subseteq\Th$.

\begin{theorem}\label{bound}
Let $n$ be a split level, and let $u<v$ be as in Lemma~\ref{adjacent}. Put $\delta=v-u\ge1$.
\begin{enumerate}[label=\textup{(\alph*)}]
\item If $u\in A_n$ and $v\in B_n$, then $nd\le\phi_S+\phi_T-\delta$.
\item If $u\in B_n$ and $v\in A_n$, then $nd\le\phi_S+\phi_T+2-\delta$.
\end{enumerate}
In all cases $nd\le\phi_S+\phi_T+1$. Consequently $M(I)\le\lfloor(\phi_S+\phi_T+1)/d\rfloor$ and
\[
\reg\RR(I)\le\max\Big\{\reg\FF(I),\ \Big\lfloor\frac{\phi_S+\phi_T+1}{d}\Big\rfloor+1\Big\}.
\]
\end{theorem}

\begin{proof}
By Lemma~\ref{adjacent}(ii), no integer $w$ with $u<w<v$ lies in $\Sigma\cup(nd-\Th)$, that is,
\begin{equation}\label{gapfact}
w\notin\Sigma\quad\text{and}\quad nd-w\notin\Th\qquad\text{for all } w\in\ZZ \text{ with } u<w<v .
\end{equation}

(a) Since $v\in B_n$, we have $v\notin\Sigma$, so $v\le\phi_S$ by \eqref{frobfact}. Since $u\in A_n$, we have $nd-u\notin\Th$, so $nd-u\le\phi_T$. Therefore
\[
nd=(nd-u)+v-\delta\le\phi_T+\phi_S-\delta .
\]

(b) Since $u\in B_n$, we have $u\notin\Sigma$; together with \eqref{gapfact}, none of $u,u+1,\dots,v-1$ lies in $\Sigma$. In particular $v-1\notin\Sigma$, so $v-1\le\phi_S$. Since $v\in A_n$, we have $nd-v\notin\Th$; together with \eqref{gapfact}, none of $nd-v,\,nd-(v-1),\dots,nd-(u+1)$ lies in $\Th$. In particular $nd-(u+1)\notin\Th$, so $nd-u-1\le\phi_T$. Therefore
\[
nd=(v-1)+(nd-u-1)+2-\delta\le\phi_S+\phi_T+2-\delta .
\]

Since $\delta\ge1$, both (a) and (b) give $nd\le\phi_S+\phi_T+1$. As $M(I)$ is a split level (or $M(I)=0$), this gives $M(I)\le\lfloor(\phi_S+\phi_T+1)/d\rfloor$, and the bound for $\reg\RR(I)$ follows from Theorem~\ref{main}.
\end{proof}

The bound of Theorem~\ref{bound} is attained in the following two situations.

\begin{theorem}\label{frob}
Assume $\Sigma\neq\NN$ and $\Th\neq\NN$, that is, $\phi_S,\phi_T\ge1$.
\begin{enumerate}[label=\textup{(\alph*)}]
\item If $d\mid\phi_S+\phi_T+1$, then $n_0=(\phi_S+\phi_T+1)/d$ is the largest split level, $x^{\phi_S+1}y^{\phi_T+1}\in\rt{I^{n_0}}\setminus I^{n_0}$, and
\[
\reg\RR(I)=\max\{\reg\FF(I),\ n_0+1\}.
\]
\item If $\phi_S-1\in\Sigma$, $\phi_T-1\in\Th$ and $d\mid\phi_S+\phi_T-1$, then $n_1=(\phi_S+\phi_T-1)/d$ is the largest split level, $x^{\phi_S}y^{\phi_T}\in\rt{I^{n_1}}\setminus I^{n_1}$, and
\[
\reg\RR(I)=\max\{\reg\FF(I),\ n_1+1\}.
\]
\end{enumerate}
\end{theorem}

\begin{proof}

(a) The integer $\phi_S+\phi_T+1$ is positive and divisible by $d$, so $n_0\ge1$. Put $n=n_0$, so that $nd=\phi_S+\phi_T+1$, and
\[
u=\phi_S,\qquad v=\phi_S+1 .
\]
Both lie in $[0,nd]$, since $u\ge0$ and $nd-v=\phi_T\ge0$.
\begin{itemize}
\item $u\in B_n$: indeed $u=\phi_S\notin\Sigma$, and $nd-u=\phi_T+1\in\Th$.
\item $v\in A_n$: indeed $v=\phi_S+1\in\Sigma$, and $nd-v=\phi_T\notin\Th$.
\end{itemize}
Since $v=u+1$, there is no integer strictly between $u$ and $v$. By Lemma~\ref{adjacent}, $n_0$ is a split level, so $M(I)\ge n_0$. By Theorem~\ref{bound}, every split level $n$ satisfies $nd\le\phi_S+\phi_T+1=n_0d$, so $M(I)\le n_0$. Hence $M(I)=n_0$, and Theorem~\ref{main} gives the formula for $\reg\RR(I)$. Finally, the interval $[a,b]=[u,v]$ meets $\Sigma$ (at $v$) and $nd-\Th$ (at $u$), but not $D_n$ by \eqref{ABD}; so by Proposition~\ref{criteria}(c),
\[
x^by^{nd-a}=x^{\phi_S+1}y^{n_0d-\phi_S}=x^{\phi_S+1}y^{\phi_T+1}\in\rt{I^{n_0}}\setminus I^{n_0}.
\]

(b) The integer $\phi_S+\phi_T-1\ge1$ is divisible by $d$, so $n_1\ge1$. Put $n=n_1$, so that $nd=\phi_S+\phi_T-1$, and
\[
u=\phi_S-1,\qquad v=\phi_S .
\]
Both lie in $[0,nd]$, since $u\ge0$ and $nd-v=\phi_T-1\ge0$.
\begin{itemize}
\item $u\in A_n$: indeed $u=\phi_S-1\in\Sigma$ by assumption, and $nd-u=\phi_T\notin\Th$.
\item $v\in B_n$: indeed $v=\phi_S\notin\Sigma$, and $nd-v=\phi_T-1\in\Th$ by assumption.
\end{itemize}
Again $v=u+1$, so $n_1$ is a split level by Lemma~\ref{adjacent}, and Proposition~\ref{criteria}(c) applied to $[a,b]=[u,v]$ gives
\[
x^by^{nd-a}=x^{\phi_S}y^{n_1d-\phi_S+1}=x^{\phi_S}y^{\phi_T}\in\rt{I^{n_1}}\setminus I^{n_1}.
\]
It remains to show that $n_1$ is the largest split level. We have $d\ge3$: if $d=2$, then $|S|\ge3$ forces $S=\{0,1,2\}$, so $\Sigma=\NN$, contrary to our assumption. By Theorem~\ref{bound}, every split level $n$ satisfies
\[
nd\le\phi_S+\phi_T+1=n_1d+2<(n_1+1)d,
\]
so $n\le n_1$. Hence $M(I)=n_1$, and Theorem~\ref{main} gives the formula for $\reg\RR(I)$.
\end{proof}


\begin{corollary}\label{positive}
The equality $\reg\RR(I)=\reg\FF(I)$ holds in each of the following cases:
\begin{enumerate}[label=\textup{(\alph*)}]
\item $d\cdot\reg\FF(I)\ge\phi_S+\phi_T+2$;
\item $\Sigma=\NN$ or $\Th=\NN$; for instance, if $xy^{d-1}\in I$ or $x^{d-1}y\in I$;
\item $d\mid\phi_S+\phi_T$;
\item more generally, $d\,(a_2+2)\ge\phi_S+\phi_T+2$, where $a_2=\max\{n:\ Z_n\neq\emptyset\}$ is as in Theorem~\ref{lc}.
\end{enumerate}
\end{corollary}

\begin{proof}
By Theorem~\ref{main}, it suffices in each case to show that $I$ has no split level $n\ge\reg\FF(I)$.

(a) By Theorem~\ref{bound}, every split level $n$ satisfies $nd\le\phi_S+\phi_T+1<d\cdot\reg\FF(I)$, hence $n<\reg\FF(I)$.

(b) If $\Sigma=\NN$, then $B_n=\emptyset$ for every $n$, because $u\in[0,nd]$ always lies in $\Sigma$. If $\Th=\NN$, then $A_n=\emptyset$ for every $n$, because $nd-u\ge0$ always lies in $\Th$ for $u\in[0,nd]$. In both cases no pair $u<v$ as in Lemma~\ref{adjacent} exists, so $I$ has no split level at all. The ideal contains $xy^{d-1}$ exactly when $1\in S$, which gives $\Sigma=\NN$; and it contains $x^{d-1}y$ exactly when $d-1\in S$, that is, $1\in T$, which gives $\Th=\NN$.

(d) By Theorem~\ref{lc}, $\reg\FF(I)\ge a_2+2$, so $d\cdot\reg\FF(I)\ge d(a_2+2)\ge\phi_S+\phi_T+2$, and (a) applies.

(c) By (b) we may assume $\Sigma\ne\NN$ and $\Th\ne\NN$, so $\phi_S,\phi_T\ge1$ and $n=(\phi_S+\phi_T)/d$ is a positive integer. The integer $u=\phi_S$ satisfies $u\notin\Sigma$ and $nd-u=\phi_T\notin\Th$, so $u\in Z_n$ and $a_2\ge n$. Hence
\[
d(a_2+2)\ge nd+2d=\phi_S+\phi_T+2d\ge\phi_S+\phi_T+2,
\]
and (d) applies.
\end{proof}


\section{Necessary conditions for $\reg\RR(I)>\reg\FF(I)$}\label{necessary}

In this section we use Ap\'ery sets to obtain conditions that every counterexample to \eqref{EU} must satisfy. Since $d\in S$ and $d=d-0\in T$, the integer $d$ lies in both $\Sigma$ and $\Th$. For a residue class $c\in\ZZ/d\ZZ$ let
\[
w_c=\min\big(\Sigma\cap(c+d\ZZ)\big),\qquad \tau_c=\min\big(\Th\cap(c+d\ZZ)\big)
\]
be the Ap\'ery elements of $\Sigma$ and $\Th$ with respect to $d$; they exist because $\Sigma$ and $\Th$ contain all integers larger than $\phi_S$ and $\phi_T$, respectively. Since $d\in\Sigma$, the elements of $\Sigma$ in the class of $c$ are exactly $w_c,\,w_c+d,\,w_c+2d,\dots$, that is, $\Sigma\cap(c+d\ZZ)=w_c+d\NN$; similarly $\Th\cap(c+d\ZZ)=\tau_c+d\NN$. Hence, for all integers $u\equiv c$ and $v\equiv c\pmod d$,
\begin{equation}\label{aperytest}
u\notin\Sigma\iff u\le w_c-d,\qquad v\notin\Th\iff v\le\tau_c-d .
\end{equation}
In particular, the largest integer not in $\Sigma$ is $\phi_S=\max_c w_c-d$, and similarly $\phi_T=\max_c\tau_c-d$.

\begin{lemma}\label{a2apery}
Let $n\in\ZZ$. Then $Z_n\neq\emptyset$ if and only if $nd\le w_c+\tau_{-c}-2d$ for some $c\in\ZZ/d\ZZ$. Hence
\begin{equation}\label{apsum}
d\,\big(a_2(\FF(I))+2\big)=\max_{c\in\ZZ/d\ZZ}\,(w_c+\tau_{-c}),
\end{equation}
and $Z_m=\emptyset$ for every $m\ge\reg\FF(I)-1$.
\end{lemma}

\begin{proof}
Let $u\in Z_n$, and let $c$ be the class of $u$ modulo $d$; then $nd-u$ lies in the class $-c$. Since $u\notin\Sigma$ and $nd-u\notin\Th$, \eqref{aperytest} gives
\[
u\le w_c-d\qquad\text{and}\qquad nd-u\le\tau_{-c}-d .
\]
Adding these inequalities gives $nd\le w_c+\tau_{-c}-2d$.

Conversely, suppose $nd\le w_c+\tau_{-c}-2d$ for some $c$, and put $u=w_c-d$. Then $u\equiv c$ and $u\le w_c-d$, so $u\notin\Sigma$ by \eqref{aperytest}. Moreover $nd-u\equiv-c$ and
\[
nd-u\le(w_c+\tau_{-c}-2d)-(w_c-d)=\tau_{-c}-d,
\]
so $nd-u\notin\Th$ by \eqref{aperytest}. Thus $u\in Z_n$.

Since $w_c+\tau_{-c}\equiv c+(-c)\equiv0\pmod d$, the number $(w_c+\tau_{-c})/d$ is an integer, and the largest $n$ with $nd\le w_c+\tau_{-c}-2d$ is $(w_c+\tau_{-c})/d-2$. Taking the maximum over $c$ gives \eqref{apsum}. Finally, $\reg\FF(I)\ge a_2+2$ by Theorem~\ref{lc}, so every $m\ge\reg\FF(I)-1$ satisfies $m>a_2$, and hence $Z_m=\emptyset$.
\end{proof}

\begin{theorem}\label{unit}
Assume $\reg\RR(I)>\reg\FF(I)$, let $n\ge\reg\FF(I)$ be a split level (one exists by Theorem~\ref{main}), and let $u<v$ be as in Lemma~\ref{adjacent}. Then $v=u+1$, and one of the following holds:
\begin{enumerate}[label=\textup{(\alph*)}]
\item $u\in A_n$ and $u+1\in B_n$, that is, $u\in\Sigma$, $u+1\notin\Sigma$, $nd-u\notin\Th$, $nd-u-1\in\Th$; in this case $d+1\notin\Sigma\cup\Th$;
\item $u\in B_n$ and $u+1\in A_n$, that is, $u\notin\Sigma$, $u+1\in\Sigma$, $nd-u\in\Th$, $nd-u-1\notin\Th$; in this case $d-1\notin\Sigma\cup\Th$.
\end{enumerate}
In particular, if $d-1\in\Sigma\cup\Th$ and $d+1\in\Sigma\cup\Th$, then $\reg\RR(I)=\reg\FF(I)$.
\end{theorem}

\begin{proof}
Let $w$ be an integer with $u<w<v$. By Lemma~\ref{adjacent}(ii), $w\notin\Sigma$ and $nd-w\notin\Th$, that is, $w\in Z_n$. Since $n\ge\reg\FF(I)$, Lemma~\ref{a2apery} gives $Z_n=\emptyset$. Hence there is no such $w$, and $v=u+1$. By Lemma~\ref{adjacent}(i), either $u\in A_n$, $u+1\in B_n$, or $u\in B_n$, $u+1\in A_n$; writing out the definitions of $A_n$ and $B_n$ gives the four conditions in (a) and in (b).

Since $n-1\ge\reg\FF(I)-1$, Lemma~\ref{a2apery} also gives $Z_{n-1}=\emptyset$, that is,
\begin{equation}\label{Zn-1}
\text{for every } j\in\ZZ:\quad j\in\Sigma\ \text{ or }\ (n-1)d-j\in\Th.
\end{equation}

(a) Take $j=u-d$ in \eqref{Zn-1}. Since $(n-1)d-j=nd-u\notin\Th$, we get $u-d\in\Sigma$. If $d+1\in\Sigma$, then $u+1=(u-d)+(d+1)\in\Sigma$, a contradiction; hence $d+1\notin\Sigma$. Next take $j=u+1$ in \eqref{Zn-1}. Since $u+1\notin\Sigma$, we get $(n-1)d-u-1\in\Th$. If $d+1\in\Th$, then $nd-u=\big((n-1)d-u-1\big)+(d+1)\in\Th$, a contradiction; hence $d+1\notin\Th$.

(b) Take $j=u$ in \eqref{Zn-1}. Since $u\notin\Sigma$, we get $(n-1)d-u\in\Th$. If $d-1\in\Th$, then $nd-u-1=\big((n-1)d-u\big)+(d-1)\in\Th$, a contradiction; hence $d-1\notin\Th$. Next take $j=u+1-d$ in \eqref{Zn-1}. Since $(n-1)d-j=nd-u-1\notin\Th$, we get $u+1-d\in\Sigma$. If $d-1\in\Sigma$, then $u=(u+1-d)+(d-1)\in\Sigma$, a contradiction; hence $d-1\notin\Sigma$.

Finally, if $\reg\RR(I)>\reg\FF(I)$, then by Theorem~\ref{main} there is a split level $n\ge\reg\FF(I)$, and by Lemma~\ref{adjacent} a pair $u<v$ as above; so (a) or (b) holds, and $d+1\notin\Sigma\cup\Th$ or $d-1\notin\Sigma\cup\Th$. This proves the last statement.
\end{proof}

The hypotheses of the last statement of Theorem~\ref{unit} are easy to check from $S$.
So Theorem~\ref{unit} gives many explicit families on which \eqref{EU} holds; it contains \cite[Theorem~4.4]{RTT}, where $1\in T$ and hence $\Th=\NN$.

\begin{theorem}\label{commongap}
If $\reg\RR(I)>\reg\FF(I)$, then $d\,\reg\FF(I)\le\phi_S+\phi_T+1$, and $\Sigma$ and $\Th$ have a common gap $g\ge d-1$ with $g\equiv\phi_S+\phi_T\pmod d$.
\end{theorem}

\begin{proof}
Put $L=\phi_S+\phi_T$. By Corollary~\ref{positive}(b), $\Sigma\ne\NN$ and $\Th\ne\NN$, so $\phi_S,\phi_T\ge1$.

\emph{Step 1:} By Theorem~\ref{main} there is a split level $n\ge\reg\FF(I)$, and by Theorem~\ref{bound} it satisfies $nd\le L+1$. Hence $d\,\reg\FF(I)\le nd\le L+1$. By \eqref{apsum} and $\reg\FF(I)\ge a_2+2$ (Theorem~\ref{lc}),
\begin{equation}\label{sumbound}
w_c+\tau_{-c}\le d\,(a_2+2)\le d\,\reg\FF(I)\le L+1\qquad\text{for every } c\in\ZZ/d\ZZ .
\end{equation}

\emph{Step 2:} Let $\rho_1$ and $\rho_2$ be the classes of $\phi_S$ and $\phi_T$ modulo $d$. Since $\phi_S\notin\Sigma$ and $\phi_S+d\in\Sigma$, \eqref{aperytest} gives $w_{\rho_1}=\phi_S+d$; similarly $\tau_{\rho_2}=\phi_T+d$. Put
\[
a=w_{-\rho_2}\in\Sigma,\qquad b=\tau_{-\rho_1}\in\Th .
\]
Applying \eqref{sumbound} to $c=\rho_1$ and to $c=-\rho_2$ gives
\[
\phi_S+d+b\le L+1\qquad\text{and}\qquad a+\phi_T+d\le L+1,
\]
that is,
\[
b\le\phi_T+1-d\qquad\text{and}\qquad a\le\phi_S+1-d .
\]

\emph{Step 3:} Put $e=\phi_S-a$ and $f=\phi_T-b$. By Step 2, $e\ge d-1$ and $f\ge d-1$. Moreover:
\begin{itemize}
\item $e\notin\Sigma$, since otherwise $\phi_S=a+e\in\Sigma$; similarly $f\notin\Th$, since otherwise $\phi_T=b+f\in\Th$;
\item $e\equiv\phi_S+\phi_T=L$, because $a\equiv-\rho_2\equiv-\phi_T$; similarly $f\equiv\phi_T+\phi_S=L\pmod d$.
\end{itemize}

\emph{Step 4:} Suppose, to the contrary, that $e\in\Th$ and $f\in\Sigma$. The integers $e$ and $f$ lie in the same class modulo $d$. Since $f\notin\Th$ and $e\in\Th$, \eqref{aperytest} gives $f\le\tau_L-d\le e-d$. Since $e\notin\Sigma$ and $f\in\Sigma$, it gives $e\le w_L-d\le f-d$. Then $f\le e-d\le f-2d$, which is impossible. Hence $e\notin\Th$ or $f\notin\Sigma$. In the first case $g=e$, and in the second case $g=f$, is a common gap of $\Sigma$ and $\Th$ with $g\ge d-1$ and $g\equiv L\pmod d$.
\end{proof}

\begin{corollary}\label{userthm}
Suppose every integer $f\ge d$ lies in $\Sigma\cup\Th$. Then $\reg\RR(I)=\reg\FF(I)$, except possibly when all of the following hold:
\[
d-1\notin\Sigma\cup\Th,\qquad d\mid\phi_S+\phi_T+1,\qquad \phi_S+1-d\in n_0S,\qquad \phi_T+1-d\in n_0T,
\]
where $n_0=(\phi_S+\phi_T+1)/d$.
\end{corollary}

\begin{proof}
Suppose $\reg\RR(I)>\reg\FF(I)$, and put $L=\phi_S+\phi_T$.

 By Theorem~\ref{commongap} there is a common gap $g\ge d-1$ of $\Sigma$ and $\Th$ with $g\equiv L\pmod d$. By hypothesis every integer $f\ge d$ lies in $\Sigma\cup\Th$, so $g=d-1$. Hence $d-1\notin\Sigma\cup\Th$ and $L\equiv d-1\equiv-1\pmod d$, that is, $d\mid L+1$, and $n_0=(L+1)/d$ is a positive integer.

 Put $p=\phi_S+1-d$ and $q=\phi_T+1-d$. We show $p\in\Sigma$ and $q\in\Th$. With $a=w_{-\rho_2}$ as in the proof of Theorem~\ref{commongap}, we have $a\le p$. Since $L\equiv-1$, we have $-\phi_T\equiv\phi_S+1\pmod d$, so $a\equiv p$. By \eqref{aperytest}, $p\ge a=w_{-\rho_2}$ implies $p\in\Sigma$. In the same way, $b=\tau_{-\rho_1}\le q$ and $b\equiv q$ give $q\in\Th$.

 We have $n_0d-p=(L+1)-(\phi_S+1-d)=\phi_T+d\in\Th,$ since $\phi_T+d>\phi_T$. Together with $p\in\Sigma$ this gives $p\in D_{n_0}$. Similarly $n_0d-q=\phi_S+d\in\Sigma$ and $n_0d-(n_0d-q)=q\in\Th$, so $n_0d-q\in D_{n_0}$.

By Theorem~\ref{main}, $M(I)+1=\reg\RR(I)>\reg\FF(I)$, so $M(I)\ge\reg\FF(I)$; and by Theorem~\ref{bound}, $M(I)\,d\le L+1=n_0d$, so $M(I)\le n_0$. Hence $n_0\ge\reg\FF(I)$, and Theorem~\ref{RTTfacts}(iv) together with Proposition~\ref{criteria}(a) gives $D_{n_0}=n_0S$. By Step 3, $p\in n_0S$ and $n_0d-q\in n_0S$; the latter means $q\in n_0d-n_0S=n_0T$.

Thus all four conditions hold. 
\end{proof}

\section{Questions of Rossi--Trung--Trung and Miranda-Neto--Queiroz}\label{rttq}

Rossi, Trung and Trung asked \cite[Remark~2.5]{RTT} whether
\begin{equation}\label{RTTq}
\reg\RR(I)=\min\{n\ge r_J(I)\ :\ I^{n+1}:I=I^n\}.
\end{equation}
Since $I^{n+1}:I=I^n$ for $n\ge\reg\RR(I)$ \cite[Proposition~1.5]{RTT}, the right-hand side is always at most $\reg\RR(I)$. Miranda-Neto and Queiroz showed that equality holds if the colon condition is required for all $m\ge n$ \cite[Theorem~3.11]{MNQ}, and that \eqref{RTTq} holds whenever $s^*(I)\le r_J(I)+1$ \cite[Corollary~3.13]{MNQ}, where
\[
s^*(I)=\min\{n\ge1:\ \rt{I^m}=I^m\ \text{for all } m\ge n\};
\]
they asked whether $s^*(I)\le r_J(I)+1$ always holds \cite[Question~3.14]{MNQ}. We use two known facts: $\reg\RR(I)=\max\{r_J(I),s^*(I)\}$ \cite[Theorem~2.4]{RTT}, \cite[Lemma~3.10]{MNQ}, and $\rt{I^{n+1}}:I=\rt{I^n}$ for all $n$ \cite[Proposition~2.5(a)]{MNQ}. By the latter and Theorem~\ref{RTTfacts}(iii),
\begin{equation}\label{rrcol}
I^n\subseteq I^{n+1}:I\subseteq\rt{I^n}\quad\text{for all } n,\qquad
I^{n+1}:I=\rt{I^n}\quad\text{for } n+1\ge\reg\RR(I).
\end{equation}
For monomial ideals the colon $I^{n+1}:I$ is described by intervals, as in Lemma~\ref{window}.

\begin{lemma}\label{colonwindow}
Let $n\ge1$ and $p,q\in\NN$. Then $x^py^q\in I^{n+1}:I$ if and only if $\big((n+1)S-s\big)\cap[nd-q,p]\neq\emptyset$ for every $s\in S$.
\end{lemma}

\begin{proof}
We have $x^py^q\in I^{n+1}:I$ if and only if $x^{p+s}y^{q+d-s}\in I^{n+1}$ for all $s\in S$. By Lemma~\ref{window}(a), this means that $(n+1)S$ meets $[(n+1)d-(q+d-s),\,p+s]=[nd-q,p]+s$ for every $s\in S$.
\end{proof}

\begin{example}\label{rttcounter}
Let $I=(x^{28},\,x^{24}y^{4},\,x^{3}y^{25},\,y^{28})$, that is, $d=28$ and $S=\{0,3,24,28\}$, and let $J=(x^{28},y^{28})$. Then
\[
r_J(I)=9,\qquad I^{10}:I=I^{9},\qquad I^{11}:I\neq I^{10},\qquad \reg\RR(I)=\reg\FF(I)=11.
\]
Hence $\min\{n\ge r_J(I):I^{n+1}:I=I^n\}=9<11=\reg\RR(I)$, and \eqref{RTTq} fails.
\end{example}

\begin{proof}
The values of $r_J(I)$, $\reg\FF(I)$ and the two colon ideals are obtained with the following Macaulay2 \cite{M2} session; $\reg\FF(I)$ is computed as the regularity of the coordinate ring $k[I_d]$ of the projective monomial curve.
\begin{verbatim}
R = QQ[x,y];
I = ideal(x^28, x^24*y^4, x^3*y^25, y^28);  J = ideal(x^28, y^28);
r = 0; while not isSubset(I^(r+1), J*I^r) do r = r+1;
r                                     -- 9
I^10 : I == I^9                       -- true
I^11 : I == I^10                      -- false
U = QQ[u,v]; V = QQ[z_0..z_3];
f = map(U, V, {v^28, u^3*v^25, u^24*v^4, u^28});
regularity(V^1 / ker f)               -- 11
\end{verbatim}
Since $d-1=27=9\cdot3\in\Sigma$ and $d+1=29=25+4\in\Th$, Theorem~\ref{unit} gives $\reg\RR(I)=\reg\FF(I)=11$.
\end{proof}

The failure of \eqref{RTTq} has a simple explanation in terms of sumsets. One has $125\notin10S$: if $125=28a+24b+3c$ with $a,b,c\in\NN$, then $a\equiv2\pmod3$, so $a=2$, and $69=24b+3c$ forces $a+b+c\ge11$. On the other hand $125\in\Sigma$ and $280-125=155=3\cdot25+20\cdot4\in\Th$, so $125\in D_{10}$. Hence $x^{125}y^{155}\in\rt{I^{10}}\setminus I^{10}$ by Lemma~\ref{window}, and $x^{125}y^{155}\in(I^{11}:I)\setminus I^{10}$ by \eqref{rrcol}. For $n=9$, the following Macaulay2 computation shows that $\rt{I^9}$ is generated by $I^9$ and the four monomials $x^uy^{252-u}$ with $u\in D_9\setminus9S=\{97,101,122,125\}$. Here $\rt{I^9}$ is computed as $I^{13}:(x^{112},y^{112})$, that is, the term $t=4$ of the union in Lemma~\ref{RRlemma}. This single term already equals $\rt{I^9}$: it is contained in $\rt{I^9}$ by Lemma~\ref{RRlemma}; conversely, if $f\in\rt{I^9}$, then $fx^{112},fy^{112}\in\rt{I^9}\,I^4\subseteq\rt{I^{13}}=I^{13}$, where the last equality holds by Theorem~\ref{RTTfacts}(iii), since $13\ge\reg\RR(I)=11$.
\begin{verbatim}
S = {0,3,24,28}; T = apply(S, s -> 28 - s);
sumset = (A, n) -> ( B := {0};
    for i from 1 to n do
        B = unique flatten apply(B, b -> apply(A, a -> a+b));
    set B );
Sig = sumset(S, 84); Th = sumset(T, 84);
D9 = set select(toList(0..252),
         u -> member(u, Sig) and member(252-u, Th));
toList(D9 - sumset(S, 9))             -- {97, 101, 122, 125}
RR9 = I^13 : ideal(x^112, y^112);
RR9 == I^9 + ideal(x^97*y^155, x^101*y^151,
                   x^122*y^130, x^125*y^127)    -- true
\end{verbatim}
By Lemma~\ref{colonwindow}, none of these four monomials lies in $I^{10}:I$, because
\[
97+28=101+24=122+3=125+0=125\notin10S ;
\]
so $I^{10}:I=I^9$ by \eqref{rrcol}. Thus the condition $I^{n+1}:I=I^n$ is not monotone in $n$: it holds for $n=9$, fails for $n=10$, and holds for all $n\ge11$.

Example~\ref{rttcounter} also answers \cite[Question~3.14]{MNQ} negatively. Since $\reg\RR(I)=\max\{r_J(I),s^*(I)\}$ and $\reg\RR(I)=11>9=r_J(I)$, we get $s^*(I)=11=r_J(I)+2$.

\section{Examples}\label{examples}
Trung's counterexample \cite{Tr} to \eqref{EU} has $\reg\RR(I)=\reg\FF(I)+1=r_J(I)+1$, and so do all the counterexamples in the literature that we are aware of. This raises two natural questions: is the difference $\reg\RR(I)-\reg\FF(I)$ always at most $1$, and is $\reg\RR(I)\le r_J(I)+1$ whenever \eqref{EU} fails? 

In this section we show that both questions have a negative answer. We give two explicit ideals for which \eqref{EU} fails: one with $\reg\RR(I)-\reg\FF(I)=2$ (Example~\ref{ex257}) and one with $\reg\RR(I)-\reg\FF(I)=3$ (Example~\ref{ex1293}).
 In both cases the computation follows the same four steps.
\begin{enumerate}[label=\textup{(\arabic*)}]
\item Compute the Frobenius numbers $\phi_S$ and $\phi_T$.
\item Determine the largest split level $M(I)$, using Theorem~\ref{frob} or Theorem~\ref{bound} together with Lemma~\ref{adjacent}.
\item Determine $\reg\FF(I)$. By Theorem~\ref{RTTfacts}(ii) and Proposition~\ref{criteria}(a),
\begin{equation}\label{regFmin}
\reg\FF(I)=\min\{n\ge r_J(I):\ nS=D_n\},
\end{equation}
and $r_J(I)=\min\{n:\ (n+1)S=nS\cup(nS+d)\}$ by Section~\ref{setup}. Hence, if $r_J(I)=r$ and $rS=D_r$, then $\reg\FF(I)=r$.
\item Conclude with Theorem~\ref{main}: $\reg\RR(I)=\reg\GG(I)=\max\{\reg\FF(I),M(I)+1\}$.
\end{enumerate}
Steps (1) and (3) are finite computations with sets of integers. We record the Macaulay2 \cite{M2} code that performs them; it uses the following two functions. The first returns a table \verb+m+ with \verb+m#u+ true if and only if $u\in\langle A\rangle$, for $0\le u\le N$ (an integer $u\ge1$ lies in $\langle A\rangle$ if and only if $u-a\in\langle A\rangle$ for some $a\in A$, $a>0$); the second returns the sumset $nA$.
\begin{verbatim}
semigroupTable = (A, N) -> (
    m := new MutableList from toList((N+1):false);  m#0 = true;
    for i from 1 to N do
        m#i = any(A, a -> a > 0 and a <= i and m#(i-a));
    m );
sumset = (A, n) -> ( B := set{0};
    for i from 1 to n do
        B = set flatten apply(toList B, b -> apply(A, a -> a+b));
    B );
\end{verbatim}
To certify a Frobenius number we use the following observation: if $\phi\notin\Sigma$ and the $d$ integers $\phi+1,\dots,\phi+d$ all lie in $\Sigma$, then $\phi=\phi_S$. Indeed, every integer $u>\phi+d$ can be written as $u=u'+kd$ with $\phi<u'\le\phi+d$ and an integer $k\ge1$, and $d\in\Sigma$. The same holds for $\Th$, since $d\in T$.

\begin{example}[A gap of two]\label{ex257}
Let $d=257$ and $S=\{0,70,180,257\}$, that is,
\[
I=(y^{257},\ x^{70}y^{187},\ x^{180}y^{77},\ x^{257}),\qquad T=\{0,77,187,257\}.
\]
Then
\[
r_J(I)=\reg\FF(I)=26,\qquad M(I)=27,\qquad \reg\RR(I)=\reg\GG(I)=28 .
\]
\end{example}

\begin{proof}
\emph{Step 1: Frobenius numbers.} We have $\phi_S=3323$ and $\phi_T=3615$. For instance,
\[
3324=35\cdot70+2\cdot180+2\cdot257\in\Sigma,\qquad 3616=33\cdot77+3\cdot187+2\cdot257\in\Th,
\]
and the observation above, applied with the following code, shows that $3323$ and $3615$ are the Frobenius numbers.
\begin{verbatim}
d = 257; S = {0,70,180,257}; T = apply(S, s -> d - s);
N = 30*d; sig = semigroupTable(S, N); th = semigroupTable(T, N);
phiS = max select(toList(0..N), u -> not sig#u)            -- 3323
phiT = max select(toList(0..N), u -> not th#u)             -- 3615
all(toList(phiS+1..phiS+d), u -> sig#u) and
    all(toList(phiT+1..phiT+d), u -> th#u)                 -- true
\end{verbatim}

\emph{Step 2: $M(I)=27$.} We have $\phi_S,\phi_T\ge1$ and
\[
\phi_S+\phi_T+1=6939=27\cdot257 .
\]
By Theorem~\ref{frob}(a), $n_0=27$ is the largest split level, so $M(I)=27$. Explicitly, for $n=27$ the integers $u=\phi_S=3323$ and $v=\phi_S+1=3324$ satisfy $u\in B_{27}$ and $v\in A_{27}$, and Proposition~\ref{criteria}(c) gives
\[
x^{3324}y^{3616}\in\rt{I^{27}}\setminus I^{27}.
\]

\emph{Step 3: $\reg\FF(I)=26$.} The following computation shows that
\[
2810\in26S\setminus\big(25S\cup(25S+257)\big),\qquad 27S=26S\cup(26S+257),\qquad 26S=D_{26}.
\]
The first two facts give $r_J(I)=26$, and then the third fact and \eqref{regFmin} give $\reg\FF(I)=26$.
\begin{verbatim}
-- L#0 = 25S, L#1 = 26S, L#2 = 27S
L = apply(25..27, n -> sumset(S, n));
shift = B -> set apply(toList B, u -> u + d);
member(2810, L#1 - (L#0 + shift(L#0)))            -- true
L#2 == L#1 + shift(L#1)                            -- true
L#1 == set select(toList(0..26*d),
                 u -> sig#u and th#(26*d-u))          -- true
\end{verbatim}

\emph{Step 4: conclusion.} By Theorem~\ref{main},
\[
\reg\RR(I)=\reg\GG(I)=\max\{\reg\FF(I),\ M(I)+1\}=\max\{26,28\}=28 .
\]
\end{proof}

Thus $\reg\RR(I)-\reg\FF(I)=2$ and $\reg\RR(I)=r_J(I)+2$. In particular, the natural guesses ``$\reg\RR(I)\le\reg\FF(I)+1$'' and ``$\reg\RR(I)\le r_J(I)+1$ when \eqref{EU} fails'' are both false.

\begin{example}[A gap of three]\label{ex1293}
Let $d=1293$ and $S=\{0,400,1150,1293\}$, that is,
\[
I=(y^{1293},\ x^{400}y^{893},\ x^{1150}y^{143},\ x^{1293}),\qquad T=\{0,143,893,1293\}.
\]
Then
\[
r_J(I)=\reg\FF(I)=72,\qquad M(I)=74,\qquad \reg\RR(I)=\reg\GG(I)=75 .
\]
\end{example}

\begin{proof}
\emph{Step 1: Frobenius numbers.} We have $\phi_S=71007$ and $\phi_T=25503$; this is checked exactly as in Example~\ref{ex257}:
\begin{verbatim}
d = 1293; S = {0,400,1150,1293}; T = apply(S, s -> d - s);
N = 78*d; sig = semigroupTable(S, N); th = semigroupTable(T, N);
phiS = max select(toList(0..N), u -> not sig#u)            -- 71007
phiT = max select(toList(0..N), u -> not th#u)             -- 25503
all(toList(phiS+1..phiS+d), u -> sig#u) and
    all(toList(phiT+1..phiT+d), u -> th#u)                 -- true
\end{verbatim}

\emph{Step 2: $M(I)=74$.} By Theorem~\ref{bound}, every split level $n$ satisfies
\[
1293\,n\le\phi_S+\phi_T+1=96511=74\cdot1293+829,
\]
so $M(I)\le74$. Conversely, for $n=74$ we have $nd=95682$, and we take
\[
u=70607,\qquad v=70608 .
\]
Then:
\begin{itemize}
\item $u\in B_{74}$: indeed $u\notin\Sigma$, and $nd-u=25075=117\cdot143+5\cdot893+3\cdot1293\in\Th$;
\item $v\in A_{74}$: indeed $v=137\cdot400+7\cdot1150+6\cdot1293\in\Sigma$, and $nd-v=25074\notin\Th$.
\end{itemize}
The two non-memberships are checked by
\begin{verbatim}
{sig#70607, th#25074}                     -- {false, false}
\end{verbatim}
Since $v=u+1$, Lemma~\ref{adjacent} shows that $74$ is a split level. Hence $M(I)=74$, and Proposition~\ref{criteria}(c), applied to $[a,b]=[u,v]$, gives
\[
x^{70608}y^{25075}\in\rt{I^{74}}\setminus I^{74}.
\]

\emph{Step 3: $\reg\FF(I)=72$.} The following computation shows that
\[
66300\in72S\setminus\big(71S\cup(71S+1293)\big),\qquad 73S=72S\cup(72S+1293),\qquad 72S=D_{72}.
\]
The first two facts give $r_J(I)=72$, and then the third fact and \eqref{regFmin} give $\reg\FF(I)=72$.
\begin{verbatim}
-- L#0 = 71S, L#1 = 72S, L#2 = 73S
L = apply(71..73, n -> sumset(S, n));
shift = B -> set apply(toList B, u -> u + d);
member(66300, L#1 - (L#0 + shift(L#0)))           -- true
L#2 == L#1 + shift(L#1)                            -- true
L#1 == set select(toList(0..72*d),
                 u -> sig#u and th#(72*d-u))          -- true
\end{verbatim}

\emph{Step 4: conclusion.} By Theorem~\ref{main},
\[
\reg\RR(I)=\reg\GG(I)=\max\{\reg\FF(I),\ M(I)+1\}=\max\{72,75\}=75 .
\]
\end{proof}


\section{An infinite family of counterexamples}\label{familysec}

 In this section we show that counterexamples to \eqref{EU} are not sporadic: we construct an infinite family of four-generated ideals $I_j$, where $j\ge3$ is an integer, for which \eqref{EU} fails. We compute the Frobenius numbers, the regularity of the fiber cone and the largest split level, and conclude with Theorem~\ref{main}.

\begin{theorem}\label{family}
For an integer $j\ge 3$ put $m=4j+1$, $d=70j+17$, $a=5m=20j+5$, $b=14m=56j+14$, and
\[
\begin{aligned}
I_j&=\big(x^{d},\ x^{b}y^{d-b},\ x^{a}y^{d-a},\ y^{d}\big)\\
&=\big(x^{70j+17},\ x^{56j+14}y^{14j+3},\ x^{20j+5}y^{50j+12},\ y^{70j+17}\big).
\end{aligned}
\]
Then $\FF(I_j)$ is Cohen--Macaulay, $r_J(I_j)=\reg\FF(I_j)=5j+10$, $M(I_j)=5j+10$, and
\[
\reg\RR(I_j)=\reg\GG(I_j)=5j+11 .
\]
In particular \eqref{EU} fails for every $I_j$, $j\ge3$.
\end{theorem}

The first member is $I_3=(x^{227},x^{182}y^{45},x^{65}y^{162},y^{227})$.

\subsection*{Notation}
Throughout this section $j\ge3$ is an integer; $m$, $d$, $a$, $b$ are as in Theorem~\ref{family}; $S=\{0,a,b,d\}$, so $T=\{0,\,d-b,\,d-a,\,d\}=\{0,\,14j+3,\,50j+12,\,d\}$; and $n_0=5j+10$. The key identity is
\begin{equation}\label{famkey}
2d=35m-1 .
\end{equation}
It gives $\gcd(m,d)=1$, hence $\gcd(S)=\gcd(5m,14m,d)=\gcd(m,d)=1$. Let
\[
P=\langle5,14\rangle\subseteq\NN .
\]
This is a numerical semigroup with Frobenius number $5\cdot14-5-14=51$; note that $d\in P$, since $d>51$. For $N\in P$ we define 
\[
c(N)=\min\{i+k:\ i,k\in\NN,\ 5i+14k=N\},
\]
the least number of generators $5$ and $14$ needed to write $N$.

\begin{lemma}\label{famc}
For an integer $r$ with $0\le r\le69$ let $\kappa(r)$ be the largest integer $\kappa\le r/14$ with $\kappa\equiv4r\pmod5$ (so $-4\le\kappa(r)\le4$), and put $\gamma(r)=(r-9\kappa(r))/5$. If $N=70q+r\in P$ with integers $q\ge0$ and $0\le r\le 69$, then
\[
c(N)=5q+\gamma(r).
\]
The values $\gamma(0),\dots,\gamma(69)$ are
\[
\begin{array}{l}
0,2,4,6,8,\ 1,3,5,7,9,\ 2,4,6,8,\ 1,3,5,7,9,\ 2,4,6,8,10,\ 3,5,7,9,\\
2,4,6,8,10,\ 3,5,7,9,11,\ 4,6,8,10,\ 3,5,7,9,11,\ 4,6,8,10,12,\\
5,7,9,11,\ 4,6,8,10,12,\ 5,7,9,11,13,\ 6,8,10,12;
\end{array}
\]
in particular $0\le\gamma(r)\le13$.
\end{lemma}

\begin{proof}
If $5i+14k=N$ with $i,k\in\NN$, then $i=(N-14k)/5$ and
\[
i+k=\frac{N}{5}-\frac{9k}{5},
\]
which decreases as $k$ increases. Since $i=(N-14k)/5$, an integer $k$ occurs in such a representation if and only if $i$ is a nonnegative integer, that is, if and only if
\[
0\le k\le\frac{N}{14}\qquad\text{and}\qquad 14k\equiv N\pmod5 .
\]
As $14\equiv4$ and $4\cdot4\equiv1\pmod5$, the congruence is equivalent to $k\equiv4N\pmod5$. Hence $c(N)=N/5-9k_0/5$, where $k_0$ is the largest integer $k\le N/14$ with $k\equiv4N\pmod5$; it is $\ge0$ because $N\in P$. Since $N/14=5q+r/14$ and $4N\equiv4r\pmod5$, we get $k_0=5q+\kappa(r)$, and therefore
\[
c(N)=\frac{70q+r}{5}-\frac{9(5q+\kappa(r))}{5}=5q+\frac{r-9\kappa(r)}{5}=5q+\gamma(r).
\]
The table is obtained by evaluating $\gamma$, for instance with the following Macaulay2 \cite{M2} code, where \verb+kap+ and \verb+gam+ compute $\kappa(r)$ and $\gamma(r)$ from their definitions.
\begin{verbatim}
kap = r -> max select(toList(-4..r//14), k -> (k - 4*r) % 5 == 0);
gam = r -> (r - 9*kap(r)) // 5;
G = apply(toList(0..69), gam)
    -- {0,2,4,6,8,1,3,5,7,9,2,4,6,8,1,3,5,7,9,2,4,6,8,10,
    --  3,5,7,9,2,4,6,8,10,3,5,7,9,11,4,6,8,10,3,5,7,9,11,
    --  4,6,8,10,12,5,7,9,11,4,6,8,10,12,5,7,9,11,13,6,8,10,12}
(min G, max G)                                 -- (0, 13)
\end{verbatim}
\end{proof}

\begin{lemma}\label{famsum}
For every $K\in\NN$,
\[
KS=\{mN+ld:\ N\in P,\ l\in\NN,\ c(N)+l\le K\}.
\]
Hence
\[
\Sigma=\{mN+ld:\ N\in P,\ l\in\NN\},\qquad \Th=\{td-mN:\ N\in P,\ t\in\ZZ,\ t\ge c(N)\}.
\]
\end{lemma}

\begin{proof}
An element of $KS$ is a sum of $K$ elements of $S$, say $i$ copies of $a$, $k$ copies of $b$, $l$ copies of $d$ and $K-i-k-l$ copies of $0$. It equals
\[
ia+kb+ld=m(5i+14k)+ld,\qquad i+k+l\le K .
\]
For fixed $N=5i+14k\in P$ the condition $i+k+l\le K$ can be satisfied if and only if $c(N)+l\le K$; this gives the description of $KS$, and taking the union over $K$ gives $\Sigma$. Likewise an element of $\Th$ is
\[
i(d-a)+k(d-b)+ld=(i+k+l)d-m(5i+14k),
\]
and for fixed $N=5i+14k$ the integer $t=i+k+l$ can be any integer $\ge c(N)$.
\end{proof}

\begin{lemma}\label{fammono}
Let $N\in P$ and let $s\ge1$ be an integer. Then $N+sd\in P$ and
\[
c(N+sd)\ \ge\ c(N)+sm .
\]
\end{lemma}

\begin{proof}
Since $d>51$, we have $d\in P$, and since $P$ is closed under addition, $N+sd\in P$ for all $s\in\NN$. Suppose that
\begin{equation}\label{famone}
c(M+d)\ge c(M)+m\qquad\text{for every } M\in P .
\end{equation}
Applying \eqref{famone} to $M=N,\,N+d,\,\dots,\,N+(s-1)d$, all of which lie in $P$, and adding the $s$ inequalities gives $c(N+sd)\ge c(N)+sm$. So it suffices to prove \eqref{famone}.

 For $M\in P$ let $k(M)$ be the largest integer $k\le M/14$ with $k\equiv4M\pmod5$. By the proof of Lemma~\ref{famc},
\[
c(M)=\frac{M}{5}-\frac{9}{5}\,k(M).
\]
Let $M\in P$; then $M+d\in P$, and applying this formula to $M+d$ and to $M$ and subtracting, we get
\begin{equation}\label{famdiff}
c(M+d)-c(M)-m=\frac{d}{5}-\frac{9}{5}\,\delta-m,\qquad\text{where }\ \delta=k(M+d)-k(M).
\end{equation}
\\

We use two facts.
\begin{enumerate}[label=\textup{(\roman*)}]
\item \emph{$\delta\equiv3\pmod5$.} Indeed $k(M+d)\equiv4(M+d)$ and $k(M)\equiv4M\pmod5$, so $\delta\equiv4d\pmod5$; and $d=70j+17\equiv2\pmod5$, so $4d\equiv8\equiv3\pmod5$.
\item \emph{$\delta<d/14+5$.} The half-open interval $(M/14-5,\,M/14]$ has length $5$, so it contains exactly five consecutive integers, one from each residue class modulo $5$. In particular it contains an integer $\kappa\equiv4M\pmod5$ with $\kappa\le M/14$, and by the maximality of $k(M)$ we get $k(M)\ge\kappa>M/14-5$. On the other hand $k(M+d)\le(M+d)/14$ by definition. Hence
\[
\delta<\frac{M+d}{14}-\Big(\frac{M}{14}-5\Big)=\frac{d}{14}+5=5j+6+\frac{3}{14},
\]
since $d/14=(70j+17)/14=5j+1+\frac{3}{14}$.
\end{enumerate}
By (ii), $\delta\le5j+6$. The integers in $\{5j+4,5j+5,5j+6\}$ are congruent to $4,0,1$ modulo $5$, so by (i) they are excluded, and the largest possible value is $\delta=5j+3$. Thus $\delta\le5j+3$.

 By \eqref{famdiff} we get,
\[
\begin{aligned}
c(M+d)-c(M)-m\ &\ge\ \frac{70j+17}{5}-\frac{9(5j+3)}{5}-(4j+1)\\
&=\frac{25j-10}{5}-4j-1=j-3\ \ge\ 0,
\end{aligned}
\]
because $j\ge3$. This proves \eqref{famone}, and hence the lemma.
\end{proof}

\begin{lemma}\label{famnf}
Let $x\in\ZZ$.
\begin{enumerate}[label=\textup{(\alph*)}]
\item There exist $(N,e)\in\ZZ^2$ with $x=mN+ed$. If $(N_0,e_0)$ is one such pair, then the set of all such pairs is
\[
\{(N_s,e_s):\ s\in\ZZ\},\qquad (N_s,e_s)=(N_0+sd,\ e_0-sm).
\]
\item There is an integer $s_0$ such that $N_s\in P$ if and only if $s\ge s_0$.
\item There is exactly one pair $(N,e)\in\ZZ^2$ with
\[
x=mN+ed,\qquad N\in P,\qquad N-d\notin P,
\]
namely $(N_{s_0},e_{s_0})$.
\end{enumerate}
\end{lemma}

\begin{proof}
(a) By \eqref{famkey}, $35m-2d=1$, so $x=m(35x)+(-2x)d$; thus $(35x,-2x)$ is a solution. If $(N_0,e_0)$ and $(N,e)$ are solutions, then $m(N-N_0)=d(e_0-e)$. Since $\gcd(m,d)=1$, $d$ divides $N-N_0$, say $N=N_0+sd$, and then $e=e_0-sm$. Conversely, every pair $(N_0+sd,e_0-sm)$ is a solution, because $m\cdot sd-sm\cdot d=0$.

(b) Let $\Lambda=\{s\in\ZZ:\ N_s\in P\}$.
\begin{itemize}
\item $\Lambda$ is closed upwards: if $s\in\Lambda$, then $N_{s+1}=N_s+d\in P$ because $d\in P$, so $s+1\in\Lambda$.
\item $\Lambda$ is non-empty: $N_s=N_0+sd>51$ for $s$ large, and every integer larger than $51$ lies in $P$.
\item $\Lambda$ is bounded below: $N_s<0$ for $s$ small, and $P\subseteq\NN$.
\end{itemize}
Hence $\Lambda$ has a smallest element $s_0$, and $\Lambda=\{s\in\ZZ:\ s\ge s_0\}$.

(c) By (a), the pairs in question are the $(N_s,e_s)$ with $N_s\in P$ and $N_s-d=N_{s-1}\notin P$, that is, with $s\in\Lambda$ and $s-1\notin\Lambda$. By (b) this happens exactly for $s=s_0$.
\end{proof}

\begin{definition}\label{famnfdef}
For $x\in\ZZ$, the pair $(N^*,e^*)=(N_{s_0},e_{s_0})$ of Lemma~\ref{famnf}(c) is called the \emph{normal form} of $x$. Thus $N^*\in P$, $N^*-d\notin P$, and $x=mN^*+e^*d$.
\end{definition}

For example, for $j=3$ (so $m=13$, $d=227$) and $x=533=13\cdot41$, the solutions are $(41+227s,\,-13s)$; here $N_0=41\notin P$ and $N_1=268\in P$, so $s_0=1$ and the normal form of $533$ is $(268,-13)$.

\begin{proposition}\label{famnormal}
Let $x\in\ZZ$ have normal form $(N^*,e^*)$, and let $K\in\NN$. Then:
\begin{enumerate}[label=\textup{(\alph*)}]
\item $x\in\Sigma$ if and only if $e^*\ge0$;
\item $x\in KS$ if and only if $e^*\ge0$ and $c(N^*)+e^*\le K$;
\item $Kd-x\in\Th$ if and only if $c(N^*)+e^*\le K$.
\end{enumerate}
\end{proposition}

\begin{proof}
Let $(N_s,e_s)$, $s\in\ZZ$, and $s_0$ be as in Lemma~\ref{famnf}, so that $(N^*,e^*)=(N_{s_0},e_{s_0})$.

 Let $(N_s,e_s)$ be a solution with $N_s\in P$. By Lemma~\ref{famnf}(b), $s=s_0+t$ with $t\in\NN$, so
\[
N_s=N^*+td,\qquad e_s=e^*-tm .
\]
If $t\ge1$, Lemma~\ref{fammono} applied to $N^*\in P$ gives $c(N_s)\ge c(N^*)+tm$; if $t=0$ this is an equality. Hence
\begin{equation}\label{fammonoeq}
e_s\le e^*\qquad\text{and}\qquad c(N_s)+e_s\ \ge\ c(N^*)+tm+e^*-tm\ =\ c(N^*)+e^* .
\end{equation}

 By Lemma~\ref{famsum}, and since every representation $x=mN+ld$ is one of the solutions $(N_s,e_s)$:
\begin{enumerate}[label=\textup{(\roman*)}]
\item $x\in\Sigma$ if and only if some solution has $N_s\in P$ and $e_s\ge0$;
\item $x\in KS$ if and only if some solution has $N_s\in P$, $e_s\ge0$ and $c(N_s)+e_s\le K$;
\item $Kd-x\in\Th$ if and only if $Kd-x=td-mN_s$ for some $N_s\in P$ and $t\ge c(N_s)$, that is, $x=mN_s+(K-t)d$; so if and only if some solution has $N_s\in P$ and $c(N_s)+e_s\le K$, with $e_s=K-t$.
\end{enumerate}

The normal form itself is a solution with $N^*\in P$. Conversely, if some solution with $N_s\in P$ satisfies one of the conditions in (i)--(iii), then by \eqref{fammonoeq} the normal form satisfies it too: $e^*\ge e_s\ge0$ and $c(N^*)+e^*\le c(N_s)+e_s\le K$. Hence each condition holds for some solution if and only if it holds for $(N^*,e^*)$, which proves (a), (b) and (c).
\end{proof}

Let
\[
Q=\{N\in P:\ N-d\notin P\}.
\]
By Lemma~\ref{famnf}(c), the first coordinate of every normal form lies in $Q$. Conversely:

\begin{lemma}\label{famnfall}
The map $Q\times\ZZ\to\ZZ$, $(N,e)\mapsto mN+ed$, is a bijection, and its inverse sends $x$ to its normal form. In particular, for every $N\in Q$ and every $e\in\ZZ$, the normal form of $mN+ed$ is $(N,e)$.
\end{lemma}

\begin{proof}
Let $N\in Q$, $e\in\ZZ$ and $x=mN+ed$. Then $(N,e)$ is a solution of $x=mN'+e'd$ with $N\in P$ and $N-d\notin P$, so it is the normal form of $x$ by the uniqueness in Lemma~\ref{famnf}(c). Hence the map is injective, and it is surjective because every $x$ has a normal form.
\end{proof}

\begin{lemma}\label{famQ}
\begin{enumerate}[label=\textup{(\alph*)}]
\item $Q\subseteq[0,d+51]$, and $d+51\in Q$, $d+6\in Q$.
\item Let $N=70q+r\in Q$ with integers $q$ and $0\le r\le69$. Then $q\le j$. If $q=j$, then $r\le68$, $r-17\notin P$ and $\gamma(r)\le10$, with $\gamma(r)=10$ only for $r\in\{23,68\}$.
\item $\max\{c(N):\ N\in Q\}=5j+10$, attained at $N=d+6$.
\end{enumerate}
\end{lemma}

\begin{proof}
(a) If $N\in Q$, then $N-d\notin P$, so $N-d$ is negative or a gap of $P$; in both cases $N-d\le51$. The integers $d+51$ and $d+6$ are larger than $51$, hence in $P$, while $51$ and $6$ are gaps of $P$.

(b) By (a), $N\le d+51=70j+68<70(j+1)$, so $q\le j$; and if $q=j$, then $r\le68$ and $N-d=r-17\notin P$. By Lemma~\ref{famc}, the values $r\le68$ with $\gamma(r)\ge11$ are $37,46,51,55,60,64,65$; for all of them $r-17\in\{20,29,34,38,43,47,48\}\subseteq P$, so they do not occur. The values with $\gamma(r)=10$ are $23,32,41,50,59,68$, and $r-17\notin P$ holds exactly for $r=23$ and $r=68$, because $6,51\notin P$ while $15,24,33,42\in P$.

(c) Let $N=70q+r\in Q$. If $q\le j-1$, then $c(N)=5q+\gamma(r)\le5(j-1)+13=5j+8$ by Lemma~\ref{famc}. If $q=j$, then $c(N)=5j+\gamma(r)\le5j+10$ by (b). Finally $d+6=70j+23\in Q$ and $c(d+6)=5j+\gamma(23)=5j+10$.
\end{proof}

\begin{proof}[Proof of Theorem~\ref{family}]
For $x\in\ZZ$ we always write $(N^*,e^*)$ for its normal form.

\emph{Step 1: $\FF(I_j)$ is Cohen--Macaulay.} Let $K\in\NN$. By Proposition~\ref{famnormal}(a) and (c),
\[
D_K=\Sigma\cap(Kd-\Th)=\{x\in\ZZ:\ e^*\ge0,\ c(N^*)+e^*\le K\},
\]
and by Proposition~\ref{famnormal}(b) this set is $KS$. So $KS=D_K$ for every $K\ge0$, and $\FF(I_j)$ is Cohen--Macaulay by Theorem~\ref{lc}.

\emph{Step 2: $\reg\FF(I_j)=r_J(I_j)=5j+10$.} By Proposition~\ref{famnormal}(a) and (c),
\[
x\in Z_K\iff e^*\le-1\ \text{ and }\ c(N^*)+e^*>K .
\]
By Lemma~\ref{famnfall}, the pairs $(N^*,e^*)$ run over all of $Q\times\ZZ$. For fixed $N^*=N\in Q$, an integer $e$ with $e\le-1$ and $e>K-c(N)$ exists if and only if $e=-1$ works, that is, if and only if $K\le c(N)-2$. Hence
\[
Z_K\ne\emptyset\iff K\le c(N)-2\ \text{ for some } N\in Q,
\]
and therefore, by Lemma~\ref{famQ}(c),
\[
a_2(\FF(I_j))+2=\max\{c(N):\ N\in Q\}=5j+10 .
\]
Since $\FF(I_j)$ is Cohen--Macaulay (Step~1), $H^1_{\FF_+}(\FF)=0$, and Theorem~\ref{lc} gives $\reg\FF(I_j)=a_2+2=5j+10$. Finally, by \eqref{regFmin} and Step~1, $\reg\FF(I_j)=\min\{n\ge r_J(I_j):\ nS=D_n\}=r_J(I_j)$.

\emph{Step 3: $\phi_S$.} By Proposition~\ref{famnormal}(a), $x\notin\Sigma$ if and only if $e^*\le-1$. For such $x$,
\[
x=mN^*+e^*d\le m\max Q-d=m(d+51)-d
\]
by Lemma~\ref{famQ}(a), with equality for $(N^*,e^*)=(d+51,-1)$, which is a normal form by Lemma~\ref{famnfall}. Hence
\[
\phi_S=m(d+51)-d=280j^2+272j+51 .
\]

\emph{Step 4: $\phi_T$.} Let $y\in\ZZ$ and let $(N^*,e^*)$ be the normal form of $x=-y$. By Proposition~\ref{famnormal}(c) with $K=0$, $y=0\cdot d-x\in\Th$ if and only if $c(N^*)+e^*\le0$. Hence $y\notin\Th$ if and only if $e^*\ge1-c(N^*)$, and then
\[
y=-mN^*-e^*d\le\big(c(N^*)-1\big)d-mN^*,
\]
with equality for $e^*=1-c(N^*)$. By Lemma~\ref{famnfall} every $N\in Q$ occurs, so
\[
\phi_T=\max\{V(N):\ N\in Q\},\qquad V(N)=(c(N)-1)d-mN .
\]
Write $N=70q+r$ with integers $q$ and $0\le r\le69$; by Lemma~\ref{famQ}(b), $q\le j$. Since $5d-70m=70j+15$, Lemma~\ref{famc} gives
\[
V(N)=V(q,r):=(5q+\gamma(r)-1)d-m(70q+r)=q(70j+15)+(\gamma(r)-1)d-mr,
\]
which for fixed $r$ increases with $q$. Put $A=V(j,23)=V(d+6)$; note that
\[
A-V(j,r)=(10-\gamma(r))d-(23-r)m .
\]
We show $V(q,r)\le A$ for every $N=70q+r\in Q$.

\noindent\emph{Case $q=j$.} By Lemma~\ref{famQ}(b), $\gamma(r)\le10$, with equality only for $r=23,68$; and $A-V(j,68)=45m>0$. If $\gamma(r)=9$, then $r\ge9$, so $A-V(j,r)\ge d-14m=14j+3>0$. If $\gamma(r)\le8$, then $A-V(j,r)\ge2d-23m=48j+11>0$.

\noindent\emph{Case $q\le j-1$.} Since $V$ increases with $q$, it suffices to take $q=j-1$, with $0\le r\le69$. Then
\[
A-V(j-1,r)=(70j+15)+(10-\gamma(r))d+(r-23)m .
\]
If $\gamma(r)\le9$, this is $\ge(70j+15)+d-23m=48j+9>0$. If $\gamma(r)=10$, then $r\ge23$ and it is $\ge70j+15>0$. If $\gamma(r)=11,12,13$, the smallest such $r$ are $37,51,65$, respectively, giving the lower bounds
\[
\begin{aligned}
(70j+15)-d+14m&=56j+12,\\
(70j+15)-2d+28m&=42j+9,\\
(70j+15)-3d+42m&=28j+6,
\end{aligned}
\]
all positive.

Hence the maximum is $A$, and
\[
\phi_T=A=(5j+9)d-m(d+6)=70j^2+553j+130 .
\]
In particular
\begin{equation}\label{famphisum}
\phi_S+\phi_T+1=350j^2+825j+182=(n_0+1)d-(30j+5).
\end{equation}

\emph{Step 5: $M(I_j)\le n_0$.} By Theorem~\ref{bound} and \eqref{famphisum}, every split level $K$ satisfies $Kd\le\phi_S+\phi_T+1<(n_0+1)d$, so $K\le n_0$.

\emph{Step 6: $n_0$ is a split level.} We have $n_0d=350j^2+785j+170$. Put
\[
u=280j^2+232j+40,\qquad v=n_0d-u=70j^2+553j+130 .
\]
Expanding the products gives
\[
\begin{aligned}
u&=(14j-1)a+2b+d, & u+1&=41m+4j\,d,\\
v&=(j+8)d-6m, & v-1&=6(d-a)+(5j+2)(d-b)+3d.
\end{aligned}
\]
\begin{itemize}
\item $u\in A_{n_0}$. First, $u\in\Sigma$ by the first expression. Next, $-v=6m-(j+8)d$ with $6\notin P$, so the solutions of $-v=mN+ed$ are $(6+sd,\,-(j+8)-sm)$; since $6\notin P$ and $d+6\in Q$, the normal form of $-v$ is $(d+6,\,-(j+8)-m)=(d+6,\,-(5j+9))$. As $c(d+6)+e^*=(5j+10)-(5j+9)=1>0$, Proposition~\ref{famnormal}(c) with $K=0$ gives $v\notin\Th$.
\item $u+1\in B_{n_0}$. The solutions of $u+1=mN+ed$ are $(41+sd,\,4j-sm)$; since $41\notin P$ and $d+41\in P$, the normal form of $u+1$ is $(d+41,\,4j-m)=(d+41,-1)$. As $e^*<0$, Proposition~\ref{famnormal}(a) gives $u+1\notin\Sigma$. Finally $n_0d-(u+1)=v-1\in\Th$ by the last expression.
\end{itemize}
Since $u$ and $u+1$ are consecutive integers, Lemma~\ref{adjacent} shows that $n_0$ is a split level, and Proposition~\ref{criteria}(c), applied to $[u,u+1]$, gives
\[
x^{u+1}y^{v}\in\rt{I_j^{\,n_0}}\setminus I_j^{\,n_0}.
\]

\emph{Step 7: conclusion.} By Steps 5 and 6, $M(I_j)=n_0=5j+10$, and Theorem~\ref{main} gives
\[
\reg\RR(I_j)=\reg\GG(I_j)=\max\{5j+10,\ 5j+11\}=5j+11. \qedhere
\]
\end{proof}

\section{Conjectures}\label{comp}

We close with two conjectures. In every counterexample to \eqref{EU} that we found, including the family of Theorem~\ref{family} and Examples~\ref{ex257} and~\ref{ex1293}, the fiber cone $\FF(I)$ is Cohen--Macaulay, while \eqref{EU} held for every ideal with non-Cohen--Macaulay fiber cone that we tested. Moreover, the difference $\reg\RR(I)-\reg\FF(I)$ takes the values $0$, $1$, $2$ and $3$.

\begin{conjecture}\label{conjCM}
Let $I\subset k[x,y]$ be an $(x,y)$-primary monomial ideal generated in single degree. If $\FF(I)$ is not Cohen-Macaulay, then $\reg\RR(I)=\reg\FF(I)$.
\end{conjecture}

\begin{conjecture}\label{conjgap}
For every integer $m\ge0$ there is an $(x,y)$-primary monomial ideal $I\subset k[x,y]$ generated in single degree with $\reg\RR(I)-\reg\FF(I)=m$.
\end{conjecture}

\section*{Acknowledgements}
The first author learned Macaulay2 at the \emph{Macaulay2 Winter School} organized by the Vietnam Institute for Advanced Study in Mathematics (VIASM) at Hue University of Education, Hue, Vietnam (December 29, 2025 -- January 9, 2026), and thanks the organizers and lecturers of the school. The Macaulay2 computations in this paper were carried out with the skills acquired there.

\end{document}